\documentclass[final,3p,11pt,number,sort&compress,nopreprintline]{elsarticle}
\usepackage{lmodern}
\usepackage{microtype}
\usepackage{amsmath,amssymb,amsthm}
\usepackage{booktabs,array}
\usepackage{placeins}
\usepackage{float}
\newenvironment{resulttable}[1][!htbp]{%
  \begin{table}[#1]
  \centering\small
  \setlength{\abovecaptionskip}{5pt}%
  \setlength{\belowcaptionskip}{6pt}%
  \renewcommand{\arraystretch}{1.08}%
}{\end{table}}

\usepackage{xcolor}
\definecolor{linkblue}{RGB}{29,68,103}
\usepackage[colorlinks=true,linkcolor=linkblue,citecolor=linkblue,urlcolor=linkblue,
            bookmarksnumbered=true]{hyperref}
\hypersetup{pdftitle={Two-sided bounds on the energy norm error of frozen neural networks for layered diffusion},
            pdfauthor={Sixian Zeng}}
\theoremstyle{definition}
\newtheorem{theorem}{Theorem}[section]
\newtheorem{proposition}[theorem]{Proposition}

\patchcmd{\subsection}{\itshape}{\bfseries}{}{}
\patchcmd{\subsubsection}{\itshape}{\bfseries}{}{}
\patchcmd{\elsparagraph}{\itshape}{\bfseries}{}{}
\patchcmd{\keyword}{\textit}{\textup}{}{}
\makeatletter
\patchcmd{\MaketitleBox}{\vskip18pt}{\vskip10pt}{}{}
\patchcmd{\MaketitleBox}{\elsauthors\par\vskip10pt}{\elsauthors\par\vskip5pt}{}{}
\patchcmd{\MaketitleBox}{\itshape\elsaddress\par\vskip36pt}{\upshape\elsaddress\par\vskip9pt}{}{}
\patchcmd{\printFirstPageNotes}{\textit{Email address:\space}}{\textup{Email address:\space}}{}{}
\patchcmd{\emailauthor}{\ttfamily\expandafter\strip@prefix\meaning\@@tmp}
  {\href{mailto:#1}{\nolinkurl{#1}}}{}{}
\newcommand{\paperappendices}{%
  \appendix
  \setcounter{table}{0}%
  \renewcommand{\theHtable}{appendix.\Alph{section}.\arabic{table}}%
  \renewcommand{\thesection}{\Alph{section}}%
  \let\paper@headingnumber\@seccntformat
  \def\@seccntformat##1{\csname paper@prefix@##1\endcsname\paper@headingnumber{##1}}%
  \def\paper@prefix@section{\appendixname\nobreakspace}}
\makeatother
\begin{document}
\begin{frontmatter}
\title{Two-sided bounds on the energy norm error\\
of frozen neural networks for layered diffusion}
\author[qiuzhen]{Sixian Zeng\corref{correspondence}}
\ead{zengsx26@mails.tsinghua.edu.cn}
\affiliation[qiuzhen]{op={},organization={Qiuzhen College, Tsinghua University}}
\cortext[correspondence]{Corresponding author.}

\begin{abstract}
We give two-sided bounds on the energy-norm error of a temperature field
predicted by a frozen \(\tanh\) network for steady diffusion in two materials.
The weak equation expresses the squared error as one network integral plus
the energy of the exact solution. A conforming temperature, an equilibrated
flux and a load correction bound this common term for all predictors on the
same problem. It cancels in pairwise comparisons. We enclose the integral
separately on each material by Hermite quadrature, accounting for the stored
rational nodes, the twelfth-derivative remainder and roundoff in the network
and its gradient. For the constant and reciprocal loads studied, a prescribed
refinement with increasing precision makes the upper-to-lower bound ratio
tend to one for nonzero error at each fixed rational interface position and
positive rational conductivity contrast. In a constructed example with a
narrow transition, sampled quadrature suggested acceptance at tolerance
\(0.015\), although the certified lower bound exceeded \(0.034\). On 192
frozen predictors, cached adaptive bounds settled 191 ratio-checked
decisions in 241.37 s versus 163 (185 one-sided) in 364.90 s for
matched-witness finite element distance. Across the four problems, the
integral enclosures determined the more accurate predictor in
3,901 of 4,512 pairs without solving the PDE, including 31 pairs where
even 1,024 Gauss nodes per axis and material missed a narrow trained
gradient peak. Across 228 networks up to 4,417 parameters and four hidden
layers, 177 functionals reached width \(10^{-4}\) at a 120-second limit,
whereas all twelve four-layer width-32 networks exhausted their time
budget in both the width and absolute-error tests. Two-patch
\(p\)-adaptive finite elements were faster for direct field delivery on
the twelve original problems, leaving witness-free pairwise ranking as
the task avoiding a PDE solve.
\end{abstract}
\end{frontmatter}

\section{Introduction}\label{sec:introduction}
Suppose a materials engineer has the conductivity, the heat source and a
file of weights for a predicted temperature field. Can the field be kept
at a prescribed tolerance in the energy norm? An upper bound can certify
it, and a lower bound above tolerance can justify discarding it. A narrow
transition in the temperature gradient can fall between the quadrature
nodes and change the decision. If the engineer is free to replace the
predictor, a direct two-patch \(p\)-adaptive finite element solve is
another way to deliver a field of the required accuracy. It was faster on
the two-rectangle problems studied here.

The weak equation gives the squared error a convenient form. All dependence
on the supplied field falls into a single signed integral, and the
remaining term is the energy of the PDE solution. For absolute decisions
we enclose that energy using an auxiliary temperature and flux, which we
call the PDE witnesses. A single pair of witnesses can serve several
predictors on the same problem. If a choice between two predictors is all
that is required, the unknown energy cancels and the order can sometimes
be determined without constructing either witness---the one task below
that does not first require approximating the PDE solution itself.

Guaranteed energy bounds have a long history. The Prager--Synge identity
and reconstructions with kinematically and statically admissible fields
provide classical examples \cite{pragersynge,ladeveze,destuynder}.
Equilibrated estimators and functional bounds are developed in
\cite{ainsworth,repinbook}. Local reconstructions can be robust to a
conductivity jump under local quasi-monotonicity \cite{cai}, or to the
polynomial degree \cite{ern}. Muzalevskiy and Repin derived guaranteed
two-sided estimates of the global error of neural network approximations
to elliptic boundary value problems \cite{muzalevsky}. For a given file
of frozen weights, our integral enclosure accounts for the rational nodes
used by the program, the quadrature remainder between nodes and roundoff
in the field and its gradient. Ernst, Rekatsinas and Urban used Riesz
representations of residuals on auxiliary
domains \cite{ernst}. Dovelos bounded impedance and field errors from an
admissible potential and a charge-conserving current \cite{dovelos}.

The role of quadrature depends on how a predictor is assessed.
Deep Ritz methods minimize a discretized energy \cite{deepritz,minakowski}.
Residual training \cite{raissi} can be related to PDE error through
stability and sampling estimates \cite{mishra}. For variational
physics-informed networks, Berrone, Canuto and Pintore analyze the
interaction between test degree and quadrature precision \cite{berronequad}
and separate residual, loss and data oscillation in a reliable and
efficient estimator \cite{berrone}. Bounja et al.\ observe that exact Ritz values order the
energy errors and quantify the separation needed when the values are
approximate. They study checkpoint selection using conforming Riesz
reconstructions \cite{bounja}. Here we enclose the physical Ritz
functional itself when comparing two candidates for the same PDE.

Quadrature errors in neural variational problems can be large even for
apparently well-resolved training losses \cite{rivera,magueresse}.
Methods for enclosing integrals of piecewise analytic functions
\cite{petras} and for verified arithmetic \cite{rump,tucker} give a
basis for treating these errors. Haugen, Stepanenko and Hansen combine
network norm bounds with PDE energy estimates \cite{haugen}.
Gr\"undler, Maibaum and Petersen use boxwise bounds on the network and
its derivatives to enclose function space norms and elliptic residuals
\cite{grundler}. Damircheli uses validated integration for an upper bound
on the energy error of a feasible projection in a parabolic obstacle
problem \cite{damircheli}.

Table~\ref{tab:related-work} summarizes the closest precedents. Our
contribution is to turn the energy identity into an acceptance and
rejection test for the real field defined by a file of weights. First, both
endpoints use the same network integral, even if the predictor has a jump
in normal heat flux. Second, the integral is enclosed at the rational nodes
used by the program. Directional Taylor bounds control both the correction
for these nodes and the twelfth-order Hermite remainder on each material.
Third, the lower endpoint can detect errors missed by sampled quadrature.
We exhibit such a field and test how often each decision can be made for
a fixed pool of trained fields, intermediate iterates and perturbed weights.

Section~\ref{sec:model} describes the admissible fields.
Theorems~\ref{thm:certificate} and~\ref{thm:sharpness} distinguish a
computable enclosure from the sharpness attainable with unrestricted
refinement. Section~\ref{sec:quadrature} derives the integration rule used
in finite arithmetic. Section~\ref{sec:experiments} first tests individual
fields and measures the cost of replacing a rejected field. On four
previously studied problems, Sections~\ref{sec:assessment}
and~\ref{sec:ranking} ask what can be shared across candidates and which
pairs the integral can separate. Section~\ref{sec:scaling} tests the
limits of these computations as network width and depth increase.
Section~\ref{sec:matched-widths} compares two integrators at the same
requested enclosure widths.

\begin{resulttable}
\caption{Comparison with closely related neural-PDE certification and
validated-integration studies cited in Section~\ref{sec:introduction}.
``Input flux'' indicates whether the supplied neural predictor must carry
a companion equilibrated or conserved flux.}\label{tab:related-work}
\footnotesize
\setlength{\tabcolsep}{0pt}
\renewcommand{\arraystretch}{1.15}
\begin{tabular*}{\linewidth}{@{}l@{\extracolsep{\fill}}l c c c l@{}}
\toprule
Work & Certified quantity & Input flux & Bounds & Quadrature & Setting \\
\midrule
Muzalevskiy \& Repin~\cite{muzalevsky} & Global elliptic error        & Not req.                  & Two-sided                & Sampled  & Elliptic BVPs \\
Ernst et al.~\cite{ernst}              & Dual residual norm           & Not req.                  & Two-sided                & Sampled  & PDEs (aux.\ domains) \\
Dovelos~\cite{dovelos}                 & Impedance; field error       & Paired\textsuperscript{a} & Imped.\textsuperscript{b} & Verified & Conductivity models \\
Bounja et al.~\cite{bounja}            & Ritz error ordering          & Not req.                  & Ordering                 & Approx.  & Sym.\ coercive PDEs \\
Haugen et al.~\cite{haugen}            & Norm \& PDE energy           & Not req.                  & Upper                    & Verified & Neural PDE solvers \\
Gr\"undler et al.~\cite{grundler}      & Norms \& PDE residuals       & Not req.                  & Norms\textsuperscript{c} & Verified & Smooth \& elliptic NNs \\
Damircheli~\cite{damircheli}           & Projection energy error      & Not req.                  & Upper                    & Verified & Parabolic obstacle \\
\midrule
\textbf{Present work}                  & Energy error \(E=\|u-v\|_A\) & Not req.                  & Two-sided                & Verified & Layered diffusion \\
\bottomrule
\end{tabular*}
\par\vspace{3pt}\noindent
\begin{minipage}{\linewidth}\scriptsize\raggedright
\textsuperscript{a}\,Pairs an admissible potential with a conserved current; given only a potential, a separate solve constructs the current.\\
\textsuperscript{b}\,Two-sided bounds on impedance and upper bounds on the field energy error.\\
\textsuperscript{c}\,Encloses function-space norms and residual integrals rather than the energy error to an unknown PDE solution directly.
\end{minipage}
\end{resulttable}

\section{The field to be certified}\label{sec:model}
Let \(\Omega=(0,1)^2\), \(K_L=(0,\alpha)\times(0,1)\) and
\(K_R=(\alpha,1)\times(0,1)\), where \(0<\alpha<1\).
The scalar conductivity \(a\) is \(1\) in \(K_L\) and \(\kappa>0\) in
\(K_R\). For \(V=H^1_0(\Omega)\) and the real \(L^2(\Omega)\) pairing
\((\cdot,\cdot)\), define
\[
 A(w,\phi)=\int_\Omega a\nabla w\cdot\nabla\phi,\qquad
 \|w\|_A=A(w,w)^{1/2},\qquad
 \|r\|_{a^{-1}}^2=\int_\Omega |r|^2/a .
\]
Given \(f\in L^2(\Omega)\), the weak temperature \(u\in V\) satisfies
\begin{equation}
 A(u,\phi)=(f,\phi)\quad(\phi\in V).                         \label{eq:weak}
\end{equation}
The bounds \(0<\min(1,\kappa)\le a\le\max(1,\kappa)\) and the
Poincar\'e inequality make \(A\) coercive on \(V\), so
\eqref{eq:weak} has a unique solution. Our two physical loads are
\(f=1\) and \(f=(1+x+y)^{-1}\).

The input to verification is a frozen scalar network. For the first
set of test problems the network has two hidden layers. With
\(z=(t,y)^\top\) it is
\[
 N_\theta(t,y)=w_3^\top \tanh\!\left(W_2\tanh(W_1z+b_1)+b_2\right)+b_3 .
\]
Here \(\tanh\) acts componentwise and the two widths may differ.
In the depth study we also use the recursion
\[
 h^{(0)}=z,\qquad h^{(j)}=\tanh(W_j h^{(j-1)}+b_j)
 \quad (1\le j\le d),\qquad N_\theta=w^\top h^{(d)}+b .
\]
Each coefficient denotes the exact rational number recorded in the
weight file, including the binary rationals exported after training.
We certify the continuous real function defined by those numbers.
At every depth we use the same boundary factors. Define \(B(t)=t(1-t)\)
and write
\begin{equation}
 W(t,y)=B(t)B(y)N_\theta(t,y),\qquad v(x,y)=W(t(x),y).
                                                               \label{eq:frozen}
\end{equation}
We use either \(t(x)=x\) or the resistance coordinate
\begin{equation}
 R=\alpha+(1-\alpha)/\kappa,\qquad
 s(x)=\frac1R
 \begin{cases}
 x,&x\le\alpha,\\
 \alpha+(x-\alpha)/\kappa,&x\ge\alpha .
 \end{cases}                                                   \label{eq:resistance}
\end{equation}
Both maps are continuous, piecewise affine, and send \(0,1\) to \(0,1\).
The bubbles in \eqref{eq:frozen} therefore give zero outer trace.
The common argument \(t(\alpha)\) gives the same temperature trace on
both sides. The field is piecewise Lipschitz with matching traces, hence
\(v\in V\). For \(t=s\), the one-sided chain rules give
\[
 a\,\partial_xv=R^{-1}\partial_t W(s(x),y).
\]
The same derivative of the same smooth function is evaluated at
\(s(\alpha)\) on both sides. Thus the signed normal heat flux
\(-a\,\partial_xv\), taken in the same positive \(x\) direction, is
continuous for every choice of weights. This construction uses a straight
interface between layers of constant conductivity. Zhuang and Zhang treat
transmission conditions with a projection correction for more general
interfaces~\cite{zhuang}. The error to be certified is
\(E=\|u-v\|_A\), including both physical gradient components.

\section{Reliability, decisions and attainable sharpness}\label{sec:certificate}
For a source \(g\), introduce the signed energy functional
\(F_g(w)=\|w\|_A^2-2(g,w)\). We use a polynomial source \(f_n\) on each
material for which the balance equation can be enforced exactly, and
denote the corresponding solution of \eqref{eq:weak} by \(u_n\).
We write \(F_n=F_{f_n}\). Suppose \(\delta_n\ge 0\) satisfies
\begin{equation}
 |(f-f_n,\phi)|\le\delta_n\|\phi\|_A \quad(\phi\in V).
                                                               \label{eq:oscillation}
\end{equation}
For the constant load we set \(f_n=f\) and \(\delta_n=0\).
For the reciprocal load set \(\xi=x+y-1\), write \(T_k\) for the
Chebyshev polynomial satisfying \(T_k(\cos\theta)=\cos(k\theta)\),
and take
\begin{equation}
 f_n=\dfrac{T_{n+1}(-2)-T_{n+1}(\xi)}{(2+\xi)\,T_{n+1}(-2)},\qquad
 \delta_n=\frac{\sqrt R}{3|T_{n+1}(-2)|}.                     \label{eq:load}
\end{equation}
The first expression is a polynomial of degree at most \(n\).
Appendix~\ref{app:data} proves \eqref{eq:oscillation} and explains how
to enclose \(\delta_n\) from above.

Two auxiliary fields provide information about the unknown solution.
A conforming temperature \(z\in V\) gives a lower score \(P\).
An equilibrated flux \(q\in H(\mathrm{div},\Omega)\) satisfying
\(-\mathrm{div}\,q=f_n\) gives an upper energy \(J\). In this sign
convention \(q\) approximates \(+a\nabla u_n\), the negative of the
physical heat flux for the projected load. Their values are
\begin{equation}
 P=2(f_n,z)-\|z\|_A^2,\qquad J=\|q\|_{a^{-1}}^2 .
                                                               \label{eq:scores}
\end{equation}
Here \(H(\mathrm{div},\Omega)\) consists of square-integrable vector
fields whose distributional divergence is square integrable. For the
piecewise polynomial construction this requires matching normal traces at
the interface, measured in the same direction. The Dirichlet problem
leaves \(q\cdot n\) free on the outer boundary.

\begin{theorem}[Two-sided energy error bounds]\label{thm:certificate}
Assume \eqref{eq:oscillation}, take \(z\in V\) and an equilibrated
\(q\) as above, compute their scores by \eqref{eq:scores}, and let
\([F^-,F^+]\) be a proven enclosure of \(F_n(v)\). Set
\begin{align}
 \ell&=\max\{0,F^-+P\}, & h&=F^++J, \nonumber\\
 D&=\max\{0,\sqrt{\ell}-\delta_n\},&
 U&=\sqrt{h}+\delta_n.                                       \label{eq:endpoints}
\end{align}
Then \(D\le E\le U\). Before truncating the squared lower endpoint at
zero, the interval width for \(\|u_n-v\|_A^2\) is
\begin{equation}
 W_F+G_W,\qquad W_F=F^+-F^-,\qquad
 G_W=J-P=\sum_{K\in\{K_L,K_R\}}\int_K |q-a\nabla z|^2/a . \label{eq:gap}
\end{equation}
\end{theorem}

\noindent
For the proof, Appendix~\ref{app:primal-dual} derives separately the
exact squared loss at each endpoint and the transfer to the physical
load. Appendix~\ref{app:trial} gives the construction and exact
evaluation of \(z,q\) on the two rectangles. The integral
\([F^-,F^+]\) is computed in Section~\ref{sec:quadrature}, with the
remainder derived in Appendix~\ref{app:quadrature}. For fixed geometry,
conductivity and projected load, the same \(P,J\) and \(\delta_n\)
serve every predictor. Only \([F^-,F^+]\) depends on its weights.
Table~\ref{tab:percase} gives the bounds on the original test problems.
Table~\ref{tab:full-assessment} compares the cost of constructing and
reusing witnesses on a fixed pool of predictors. Its finite element
distance comparison uses the separate enclosure in
Appendix~\ref{app:distance}.

We compare nonnegative squared endpoints using exact rational
arithmetic. When \(\delta_n=0\) we use \(\ell,h\) directly. Otherwise
we round the lower square root down, the upper square root and
\(\delta_n\) up, and square the resulting nonnegative endpoints.
In either case the final decision concerns the original physical
error \(E\). With \(\varepsilon=3/200\), the rule is
\begin{equation}
 \begin{cases}
 \text{certified}, & U^2\le\varepsilon^2\ \text{and}\ U^2\le4D^2,\\
 \text{above tolerance}, & D^2>\varepsilon^2,\\
 \text{undecided},&\text{otherwise}.
 \end{cases}                                                  \label{eq:decide}
\end{equation}
The absolute tolerance and the factor two were fixed before the tests.
The latter requires the lower endpoint to account for at least half
the upper bound in the error norm. Equality is allowed in both
acceptance tests. Rejection requires a strict lower bound above the
tolerance. Rule~\eqref{eq:decide} intentionally couples tolerance
attainment (\(U\le\varepsilon\)) with two-sided sharpness (\(U\le2D\)),
so even an exact predictor with \(E=0\) is labeled undecided rather than
certified. To separate pure acceptance from ratio sharpness,
Tables~\ref{tab:full-assessment}, \ref{tab:full-scaling}
and~\ref{tab:scale-problems} break out one-sided passes
(\(U\le\varepsilon\)), their ratio-certified subset (\(U\le2D\)),
rejections (\(D>\varepsilon\)) and intervals straddling \(\varepsilon\).

\paragraph{Enclosure width needed for a decision}
Write \(L,H\) for the final squared endpoints actually compared, including
any outward rounding, and let \(w\) bound \(H-L\). For a requested
ratio \(\beta>1\), certification is guaranteed throughout
\[
 \frac{\beta^2}{\beta^2-1}\,w\ \le E^2\le\varepsilon^2-w,
 \qquad
 \text{and rejection is guaranteed if } E^2>\varepsilon^2+w .
\]
Indeed, \(L\le E^2\le H\) implies \(L\ge E^2-w\) and \(H\le E^2+w\).
The first lower threshold gives \(L\ge w/(\beta^2-1)\), hence
\(H\le L+w\le\beta^2 L\). The upper threshold gives
\(H\le\varepsilon^2\), and the strict rejection threshold gives
\(L>\varepsilon^2\). These sufficient conditions leave open the outcome
outside the stated ranges.

With an exact load and direct comparison of squared endpoints,
\(w=W_F+G_W\) suffices by \eqref{eq:gap}.
For example, budgeting \(\varepsilon^2/32\) each for the witness gap
and the integral width gives \(w=\varepsilon^2/16\). At \(\beta=2\)
the guaranteed acceptance range for \(E/\varepsilon\) is then
\([1/\sqrt{12},\sqrt{15}/4]\), with guaranteed rejection above
\(\sqrt{17}/4\). Equality at this last threshold can leave
\(L=\varepsilon^2\). For a projected load use \(w=H-L\) after the
load transfer and directed rounding specified above.

For comparison, suppose the distance \(d_h=\|v-z_h\|_A\) to a
reference field is known exactly and \(\|u-z_h\|_A\le\eta\).
The triangle bounds in Appendix~\ref{app:distance} pass both tests
in \eqref{eq:decide} when \(3\eta\le d_h\le\varepsilon-\eta\).
At \(\eta=\varepsilon/4\) only \(d_h=3\varepsilon/4\) qualifies.
Since \(|d_h-E|\le\eta\), a sufficient band in the true error is
\(4\eta\le E\le\varepsilon-2\eta\), nonempty for
\(\eta\le\varepsilon/6\) (about \(0.167\varepsilon\)). To cover the entire energy-identity band
above, even with exact \(d_h\), this guarantee requires
\(\eta/\varepsilon\le(1-\sqrt{15}/4)/2\), about \(0.0159\).
Its squared radius is about \(1/124\) of the witness-gap budget
\(\varepsilon^2/32\). The triangle inequality adds a radius to the
norm. In the energy identity the loss at the squared lower endpoint from
using the temperature witness is \(\|u-z\|_A^2\).

The ratio also constrains the accuracy of the temperature witness.
For an exact load and \(E>0\), acceptance implies \(L>0\). The identity
in Appendix~\ref{app:primal-dual}, equation~\eqref{eq:temp-id}, and
\(F^-\le F_f(v)\) then give
\(
 \|u-z\|_A^2\le E^2-L\le (1-\beta^{-2})E^2
\),
since \(E^2\le H\le\beta^2L\). At ratio two, the witness therefore
has error at most \(\sqrt{3}\,E/2\). Its construction can be shared
when the task is to certify several specified predictors.

\paragraph{Comparison on one physical problem}
Testing \eqref{eq:weak} with \(w\in V\) and expanding the square gives
\(\|u-w\|_A^2=\|u\|_A^2+F_f(w)\). Hence for predictors \(v_1,v_2\),
\begin{equation}
 E_2^2-E_1^2=F_f(v_2)-F_f(v_1).                              \label{eq:pair}
\end{equation}
Both \(v_1,v_2\) must lie in \(V\) and be evaluated for the same
physical problem \((\Omega,a,f)\), so the same \(\|u\|_A^2\) cancels.
If their physical functionals lie in \([l_i,h_i]\), the difference
lies in \([l_2-h_1,h_2-l_1]\). A negative upper endpoint proves a
reduction of at least \(l_1-h_2\) in squared error, even when both
predictions exceed the absolute tolerance. If \(f_n\ne f\), the
difference \(F_n(v_2)-F_n(v_1)\) gives
\(\|u_n-v_2\|_A^2-\|u_n-v_1\|_A^2\) for the projected problem.
The comparisons in Table~\ref{tab:full-ranking} use \(F_f\) throughout
and require neither witness.

\paragraph{Absolute error from the physical functional}
The depth study also integrates \(F_f(v)\) directly. To use this
integral for an absolute decision we need bounds on the common term
\(C=\|u\|_A^2\). At the zero predictor \(F_n(0)=0\), so
Theorem~\ref{thm:certificate} gives a lower bound
\(\max\{0,\sqrt{\max(0,P)}-\delta_n\}\) and an upper bound
\(\sqrt{J}+\delta_n\) for \(\|u\|_A\). Call their squares \(C^-,C^+\),
using outward square roots for a projected load and
\(C^-=\max(0,P),\ C^+=J\) for an exact load. If
\(F_f(v)\in[F_f^-,F_f^+]\), the identity above gives
\begin{equation}
 L=\max\{0,F_f^-+C^-\}\ \le E^2\le\
 H=F_f^++C^+ .                                             \label{eq:physical-absolute}
\end{equation}
These are the squared endpoints used in the absolute runs of
Table~\ref{tab:full-scaling}. The transfer from \(f_n\) to \(f\)
enters \(C^-,C^+\) once. In \eqref{eq:endpoints} the square roots to
which \(\delta_n\) is applied enclose the predictor error for the
projected load. Here they enclose the norm of the projected solution.
Thus a small load correction can contribute a larger squared width
when the predictor error is small compared with the solution norm.
Both the single-predictor test
\eqref{eq:endpoints} and the physical-functional test
\eqref{eq:physical-absolute} then use the decision rule \eqref{eq:decide}.

\begin{theorem}[Attainable relative sharpness]\label{thm:sharpness}
Fix rational \(\alpha,\kappa\) with \(0<\alpha<1,\ \kappa>0\),
either physical source above, and a network \eqref{eq:frozen} with
fixed finite depth and rational coefficients. Use conforming piecewise
tensor-polynomial witness spaces with increasing minimum degree on
both materials. With unbounded resources, follow the continuation in
Appendix~\ref{app:density}. Then the certified endpoints converge to
\(E\). If \(E>0\), every \(\beta>1\) is attained after finitely many
levels in the sense that \(0<D\le E\le U\le\beta D\).
\end{theorem}

\noindent
Appendix~\ref{app:density} proves convergence of the temperature,
flux, integration and arithmetic errors separately. Consequently
\eqref{eq:decide} eventually certifies \(0<E<\varepsilon\) and
rejects \(E>\varepsilon\) on this continuation. At \(E=\varepsilon\)
certification requires \(U=\varepsilon\) and \(D\ge\varepsilon/2\).
At \(E=0\) it requires \(U=0\). Convergence alone does not decide
these boundary cases. The continuation in Appendix~\ref{app:density}
uses exact witness solves, uniform mesh refinement and increasing
arithmetic precision. The measured procedures in
Section~\ref{sec:experiments} use 70 fractional bits, finite
degree and panel limits, and, in the scale study, a time limit.
They can return an undecided result. Attainability is pointwise in
\(\kappa\) because the work for a prescribed ratio may depend on \(\kappa\),
the weights and \(E\). For example, Appendix~\ref{app:data} gives the
contrast dependence of the reciprocal-load degree. In the equilibrated
finite element literature, Cai and Zhang obtain uniformity in the
coefficient jumps under local quasi-monotonicity~\cite{cai}, and
Ern and Vohral\'ik establish polynomial-degree robustness for patchwise
flux reconstruction~\cite{ern}.

\section{A certified network integral on each material}\label{sec:quadrature}

The PDE certificate needs the scalar integral of the energy density for a
specified load \(g\). Equation~\eqref{eq:endpoints}
uses the exactly equilibrated load \(g=f_n\). For pairwise comparisons,
the absolute test \eqref{eq:physical-absolute} and the comparison of
integrators we use the physical load \(g=f\).
On a strip of constant conductivity \(a\), let \(x=x(t)\) be the inverse
network coordinate and put \(\lambda=dx/dt\). In physical coordinates
\(\lambda=1\). In resistance coordinates \(\lambda=aR\). The area element
is \(\lambda\,dt\,dy\), and \(v_x=W_t/\lambda,\ v_y=W_y\). We therefore
integrate the density in network coordinates as
\begin{equation}
  G(t,y)=\frac{a}{\lambda}W_t^2+a\lambda W_y^2
           -2\lambda\,g(x(t),y)W .
  \label{eq:quad-density}
\end{equation}
The initial two strips meet at \(t=\alpha\) in physical coordinates and at
\(t=\alpha/R\) in resistance coordinates. All subsequent rectangles stay
within one strip. Derivatives at a strip boundary use that strip's smooth
extension.

Parametrize a rectangle \(K\) by the reference square, writing
\(t=t_0+h_1\xi_1,\ y=y_0+h_2\xi_2\). Let \(\widehat G\) denote
the density evaluated under this substitution and let
\(M_{i,k}\) bound \(\sup_{[0,1]^2}|\partial_{\xi_i}^k\widehat G|/k!\).
Six rational nodes \(z_j\) in \((0,1)\) and positive weights \(A_j\)
form a value-only quadrature rule of mass one. The rule uses the actual
nodes obtained by snapping approximate Gauss points to a rational grid.
Two constants \(b_*\) and \(H_*\) computed exactly from these nodes
control the first and twelfth derivatives, respectively.

\begin{proposition}[Certified panel integral]\label{prop:panel-integral}
Let \(\widehat G\) have continuous derivatives through order twelve on the
closed reference square. Let \([Q_K^-,Q_K^+]\) enclose the finite sum
\[
 h_1h_2\sum_{j=1}^6\sum_{k=1}^6 A_j A_k\,\widehat G(z_j,z_k).
\]
For the constants defined in Appendix~\ref{app:hermite}, a valid
truncation radius is
\begin{equation}
 r_K=h_1h_2\sum_{i=1}^2 \big(b_* M_{i,1}+H_* M_{i,12}\big).
 \label{eq:panel-radius}
\end{equation}
The exact panel integral lies in
\([Q_K^- -r_K,Q_K^+ +r_K]\). Summing both endpoints over a partition
of the two strips gives an enclosure of the entire network functional.
For each fixed finite network of Section~\ref{sec:model}, the
layerwise construction in Appendix~\hyperref[app:finite-depth]{\ref*{app:jets}}
supplies the derivative bounds and nodal intervals required here.
\end{proposition}

Appendix~\ref{app:hermite} proves Proposition~\ref{prop:panel-integral}
by integrating the Hermite interpolant at the snapped nodes.
Appendix~\ref{app:jets} constructs the derivative bounds for the value
and both gradient components. The two-layer implementation uses a
fixed-point center and an error bound at each node
(Appendix~\ref{app:rounding}). The general-depth implementation
propagates signed intervals at nodes through each hidden layer.

Each material starts with one rectangle. The adaptive integration selects
the rectangle with the largest radius and bisects the coordinate with the
larger contribution in \eqref{eq:panel-radius}. The resulting total width
is \(\sum_K (Q_K^+-Q_K^-)+2\sum_K r_K\), using the stored outward bounds.
As long as \(2\sum_K r_K\) already exceeds the requested width, evaluating
the nodes on that mesh cannot certify the request. The timing study uses
this fact to defer further node evaluations after obtaining an initial
enclosure. A timeout returns the last complete enclosure and charges work
already spent on the next mesh. Appendix~\ref{app:quad-limit} establishes
vanishing width along a specified refinement with increasing precision.
Appendix~\ref{app:mpfr} gives the enclosure used by the external interval
subdivision comparator for the same integral.

For \(d\) dense hidden layers of width \(m\), counting each
fixed-precision arithmetic operation or activation evaluation at unit
cost, a node takes \(O(dm^2)\) operations for the value and the two
derivatives. For a directional expansion through order \(k\), the
affine maps take \(O(dm^2 k)\) operations and the truncated products
take \(O(dm k^2)\). There are two directions and \(k=12\) in the
measurements. This count is for one remainder box. The number of boxes
needed for a given width depends on the trained coefficients and the
material, as illustrated in Figure~\ref{fig:scaling-relations}.

\section{Accuracy decisions and matched costs}\label{sec:experiments}

We first ask whether each of 24 supplied fields meets the tolerance and
what it costs to deliver a field of that accuracy from the PDE data.
On four of the same problems we then assess many frozen predictors with
a common witness, compare their errors in pairs and vary the width and
depth of the network at a fixed computational budget. The final
comparison measures two integrators at the same requested width for
the same physical functional. Table~\ref{tab:study-overview} summarizes
the six subsections, and Appendix~\ref{app:experiments} gives
the protocols and independent checks. Each study retains its locked
protocol: Sections~\ref{sec:orig-cert}--\ref{sec:delivery} train
two-layer width-four models by coordinate search with Simpson quadrature
and apply \eqref{eq:endpoints}, whereas
Sections~\ref{sec:assessment}--\ref{sec:scaling} train pools and deeper
networks by Adam/L-BFGS on Gauss grids, switch the nodal evaluator from
center-radius arithmetic to signed intervals for \(d\ge3\), and apply
\eqref{eq:physical-absolute} in Section~\ref{sec:scaling} so width and
absolute runs share the physical functional.

\begin{resulttable}
\caption{Overview of the empirical studies in Section~\ref{sec:experiments}.
Every certificate applies to the continuous field defined by the exact
rational coefficients recorded in the weight file. Sections~\ref{sec:assessment}
and~\ref{sec:ranking} share the same 192 frozen weights; 24 of them also enter
Section~\ref{sec:scaling}, giving 396 distinct weights across those three
studies.}\label{tab:study-overview}
\footnotesize
\setlength{\tabcolsep}{0pt}
\renewcommand{\arraystretch}{1.15}
\begin{tabular*}{\linewidth}{@{}l@{\extracolsep{\fill}}l l l l l@{}}
\toprule
Sec. & Study focus & PDEs & Frozen fields & Main budget / setup & Results \\
\midrule
\ref{sec:orig-cert}      & Single-field decision   & 12 fixed\textsuperscript{a} & 24 (\(d=2,\,m=4\))       & \(\varepsilon=0.015\), 2,048 panels    & Fig.~\ref{fig:certificates}, Table~\ref{tab:percase} \\
\ref{sec:delivery}       & Field-delivery cost     & 12 fixed                    & 24 + FE fallback         & 3 serial rounds, cold                  & Table~\ref{tab:delivery} \\
\ref{sec:assessment}     & Multi-predictor reuse   & P1--P4                      & 192 (48 / PDE)           & 6 routes; \(\varepsilon^2/32\) base    & Tables~\ref{tab:full-assessment}--\ref{tab:full-reuse}, Fig.~\ref{fig:assessment-prefix} \\
\ref{sec:ranking}        & PDE-free pair ordering  & P1--P4                      & 192 (4,512 pairs)        & 15 s, 2,048 panels                     & Table~\ref{tab:full-ranking}, Fig.~\ref{fig:checkpoint-orders} \\
\ref{sec:scaling}        & Width, depth \& penalty & P1--P4                      & 228 (\(d\le4,\,m\le64\)) & 120 s, 16,384 panels                   & Tables~\ref{tab:full-scaling}, \ref{tab:scale-problems}, Fig.~\ref{fig:scaling-relations} \\
\ref{sec:matched-widths} & Integrator comparison   & 12 fixed                    & 24 + 6 perturbed         & 15 s, 2,048 leaves\textsuperscript{b}  & Tables~\ref{tab:attainment}, \ref{tab:raised-budget}--\ref{tab:tight-pairs} \\
\bottomrule
\end{tabular*}
\par\vspace{3pt}\noindent
\begin{minipage}{\linewidth}\scriptsize\raggedright
\textsuperscript{a}\,Plus one separately constructed narrow-transition control at \((\alpha,\kappa,f)=(1/2,2,1)\).\\
\textsuperscript{b}\,Post hoc sweeps in Appendix~\ref{app:budget-study} raise the ceiling to 131,072 leaves (15 s) and 524,288 leaves (60 s).
\end{minipage}
\end{resulttable}

\subsection{Certification results for the trained fields}\label{sec:orig-cert}

Before training we fixed all twelve combinations of $\alpha\in\{1/3,7/16\}$,
$\kappa\in\{1/40,8,40\}$ and $f\in\{1,(1+x+y)^{-1}\}$. We trained one
physical-coordinate and one resistance-coordinate network for each problem.
Both had 37 parameters and the same training budget. The verifier saw the
frozen coefficients and the PDE data. The tolerance was $3/200=0.015$ and
acceptance also required $U\le 2D$. Reference-solution calculations followed
the decisions.

\begin{figure}[!htb]
\centering
\includegraphics[width=\linewidth]{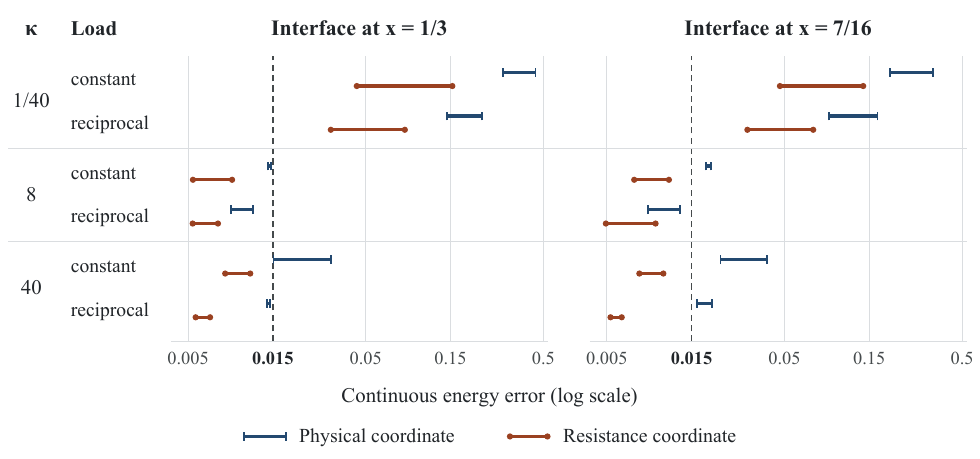}
\caption{Certified energy-error intervals \([D,U]\) for the 12 problems
fixed before training. The first column gives the right-to-left conductivity ratio \(\kappa\).
The panels share a logarithmic error scale. In each row the upper
segment with capped ends represents the physical-coordinate network and
the lower segment with dots represents the resistance-coordinate network.
The dashed vertical line marks the tolerance \(0.015\). The constant and
reciprocal loads are \(1\) and \(1/(1+x+y)\), respectively.
Endpoint decisions, including the \(U\le 2D\) check for acceptance, use
the archived rational squared bounds.}
\label{fig:certificates}
\end{figure}

Figure~\ref{fig:certificates} shows how the paired intervals move relative
to the same tolerance. With right conductivity \(1/40\), both lower bounds
remain above tolerance for every load and interface shown.

Of the 24 fields, 12 were certified within tolerance and 12 were proved to
exceed it. At $\kappa=1/40$ even the smallest of the eight lower endpoints
exceeded \(0.0309\) (Table~\ref{tab:percase}). Width and training budget
were fixed, so the observed errors do not isolate the contribution of
either. For $\kappa=8$ the physical and resistance representations passed in three
and four of four cases, respectively. For $\kappa=40$ they passed in one
and four of four. For example, at $\alpha=1/3,\ \kappa=40,\ f=1$, the
physical field had $E\ge 0.015126815848$, whereas the resistance field had
$E\le 0.011193517557$ and met the ratio condition. A retrospective
comparison using the exact error endpoints and the direct functional bounds
below proves that all twelve resistance-coordinate fields have smaller true
energy error than their paired physical-coordinate fields.
Table~\ref{tab:percase} gives a lower bound on each reduction in squared
error. This comparison concerns the particular fields trained here.

A separate control illustrates why the lower bound matters. At
\(\alpha=1/2,\ \kappa=2,\ f=1\) we fitted a two-layer, width-four
physical-coordinate network by minimizing a composite Simpson
approximation to the Ritz functional. Two sweeps updated the hidden
weights and biases, followed by a readout fit on a finer grid.
We then added to its readout the term
\[
 \frac{\tanh(128\tanh(4x-1)+2)-\tanh(128\tanh(4x-1)-2)}{32}.
\]
Its variation is concentrated near \(x=1/4\). Evaluating the functional
by a floating-point \(16\times16\) Gauss rule on each material suggested
that the field met the tolerance \(0.015\). The certified lower endpoint
was \(D\ge0.034006290717\), more than twice the tolerance. This control
was constructed separately from the 24 test networks.

\subsection{Field delivery at matched accuracy}\label{sec:delivery}

The network route certifies each predictor and, if necessary, computes a
two-patch \(p\)-adaptive finite element replacement whose certified upper
error bound meets the same absolute tolerance. The direct route computes
such a conforming piecewise tensor-polynomial field (degrees up to 12 on
each material rectangle) from the problem data. Table~\ref{tab:delivery} charges both routes
for their actual work. Each request began with empty algorithmic state. A
given PDE appears once in each of the two coordinate batches, so their
direct-solve columns are separate timings of the same twelve problems.

\begin{resulttable}
\caption{Field delivery in seconds. Entries are medians of three
serial round totals over the indicated requests. Existing includes
verification and replacement using supplied weights. With training also
includes fitting and saving the weights. The rightmost
columns use only accepted networks and match each individual network's
achieved upper bound. Direct FE uses two-patch $p$-adaptive finite
elements (degrees up to 12).}\label{tab:delivery}
\begin{tabular}{lrrrrr}
\toprule
& \multicolumn{3}{c}{All 12 problems, tolerance $0.015$}
& \multicolumn{2}{c}{Matched successes}\\
\cmidrule(lr){2-4}\cmidrule(lr){5-6}
Coordinates & Existing & With training & Direct FE & Existing & Direct FE\\
\midrule
Physical   & 12.40 & 62.66 & 4.92 & 4.26 & 0.26\\
Resistance & 20.49 & 70.42 & 4.85 & 11.20 & 0.92\\
\bottomrule
\end{tabular}
\end{resulttable}

The four physical and eight resistance predictors that passed sometimes
achieved an upper bound strictly below $0.015$. For each successful
certificate we therefore also asked a fresh finite element solve to meet
the corresponding exact rational $U^2$ in squared energy error. Every
matched solve met its target. The two rightmost columns exclude the
rejected fields and their replacement costs. In the resistance batch, the
network integrals alone cost 15.16 s and 25,920 point evaluations over
twelve requests. The four replacement fields cost 4.11 s. Each time is the
median of the corresponding three round totals. Direct two-patch
\(p\)-adaptive finite elements delivered the required fields faster in
all three rounds of both
prespecified delivery workloads, including the workload permitting reuse
described in Appendix~\ref{app:experiments}. A direct solve answers the
field-delivery question. The network certificate additionally characterizes
the specified predictor.

\subsection{Assessing several predictors with one witness}\label{sec:assessment}
For each of four previously studied problems we fixed 48 candidates. In the order
$(\alpha,\kappa,f)$ the problems P1 to P4 were $(1/3,8,1)$, $(7/16,40,r)$,
$(1/3,40,1)$ and $(7/16,1/40,r)$, with $r=(1+x+y)^{-1}$.
The pool comprised 16 terminal seed runs, 16 intermediate Adam checkpoints,
eight additional width runs, and eight perturbations of fitted weights per problem.
Together, the 96 training trajectories yielded 192 distinct weight files,
including related checkpoints and perturbations. We used these same files
for both absolute assessment and pairwise comparison. Training and both
experiments ran locally on an Intel Core i5-12500H. The counts below describe
the frozen pools. All six strict routes and the floating Gauss diagnostic were timed
together on the same candidates in the same order, with fresh state for
each problem and route in each of three cyclically rotated serial rounds
pinned to performance cores (Appendix~\ref{app:pool-protocols}). The
timings include witness or reference construction and exclude training
and replacement.

The adaptive route rebuilt its certificate for each candidate. The shared route
requested $\varepsilon^2/32$ each for the projected witness gap and the network
integral width. An undecided candidate could trigger one tighter witness, reused
thereafter for candidates undecided by the base witness. The cold control rebuilt
the base witness for every candidate. The FE distance route constructed a reference
$z_h$ with verified error $\eta$, aiming for $\eta\leq\varepsilon/4$. It directly
enclosed $\int a|\nabla v-\nabla z_h|^2$ by a materialwise Hermite rule and
expanded the resulting distance interval by the attained $\eta$ using the
triangle inequality (Appendix~\ref{app:distance}). The attained
values of $\eta/\varepsilon$ were 0.224, 0.176, 0.231 and 0.166
on P1--P4, respectively, rounded to three decimals.

\begin{resulttable}
\caption{Decisions, quadrature node evaluations and serial runtimes on the
same 192 predictors under the unified three-round rotated protocol.
To separate tolerance attainment from two-sided sharpness in~\eqref{eq:decide},
columns report one-sided acceptance ($U\le\varepsilon$), its ratio-certified
subset ($U\le2D$), strict rejection ($D>\varepsilon$) and intervals straddling
$\varepsilon$ ($D\le\varepsilon<U$); combined undecided counts equal
$(U\le\varepsilon)-(U\le2D)+\text{Strad.}$ Counts, nodes and rational
endpoints agreed across all three rounds and with the archived receipts.
Time is the median of the three four-problem totals, including witness or
reference construction.}\label{tab:full-assessment}
\footnotesize
\setlength{\tabcolsep}{0pt}
\begin{tabular*}{\linewidth}{@{}l@{\extracolsep{\fill}}rrrrrr@{}}\toprule
Route & $U\le\varepsilon$ & \& $U\le2D$ & $D>\varepsilon$ & Strad. & Nodes & Time (s) \\ \midrule
Adaptive & 64 & 64 & 127 & 1 & 1,019,232 & 252.06 \\
Shared witness & 64 & 49 & 127 & 1 & 1,020,960 & 265.06 \\
FE distance & 59 & 8 & 120 & 13 & 1,157,832 & 292.49 \\
Cold fixed witness & 63 & 42 & 127 & 2 & 1,020,960 & 321.75 \\ \midrule
FE distance, matched witnesses & 61 & 39 & 124 & 7 & 1,440,108 & 364.90 \\
Adaptive with shared witnesses & 64 & 64 & 127 & 1 & 1,004,400 & 241.37 \\
\bottomrule\end{tabular*}
\end{resulttable}

\begin{figure}[!htb]\centering
\includegraphics[width=\linewidth]{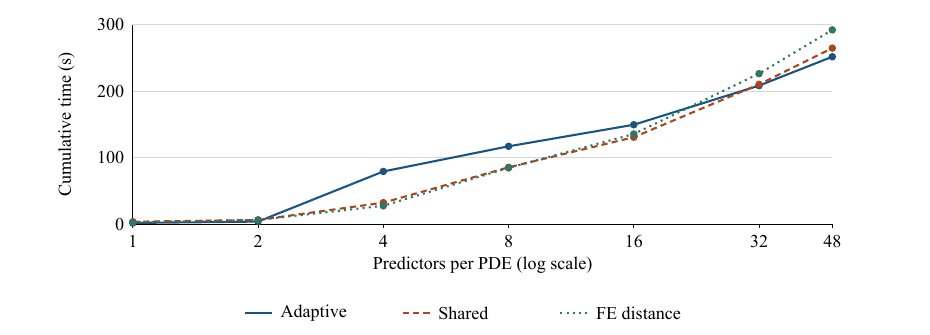}
\caption{Cumulative time to assess the first $N$ predictors of each PDE. Within each round we summed the measured prefixes over the PDEs, then took the round median. The shared route includes any additional witness refinement.}\label{fig:assessment-prefix}
\end{figure}

The adaptive route settled 191 of 192 fields under both the threshold and
ratio tests in 252.06 s (Table~\ref{tab:full-assessment}). Separating
\(U\le\varepsilon\) from \(U\le2D\) shows that most undecided outcomes on
the non-adaptive routes met the tolerance and lacked only the factor-two
lower bound. For the shared witness, 64 fields satisfied
\(U\le\varepsilon\) and 127 satisfied \(D>\varepsilon\) (191 of 192
threshold checks, only one straddling), matching adaptive; of its 16
combined undecided fields, 15 already met \(U\le\varepsilon\) (12 with
\(D=0\)). For original FE distance, 51 of 64 combined undecided fields met
\(U\le\varepsilon\) (27 with \(D=0\)) because targeting
\(\eta\le\varepsilon/4\) leaves the sufficient ratio-two band
\(4\eta\le E\le\varepsilon-2\eta\) of Section~\ref{sec:certificate} empty
on P1--P3; even on the one-sided threshold alone, it resolved 179 fields
(13 straddling) versus 191 for the shared witness. At fixed base
precision, sharing and rebuilding produced identical squared endpoints,
decisions and node counts for each field. Sharing saved construction time
on every complete pool (Table~\ref{tab:full-reuse}), lowering total median
time by 17.6\% (321.75 to 265.06 s) by eliminating 47 redundant base
builds per PDE. Each round used one base witness and one enriched witness
per problem, accounting for 1.71\% of the shared-route time (median of the
three four-problem round percentages). Enrichment moved seven of the 23
base-undecided fields into the ratio-certified column (and one from
straddling to \(U\le\varepsilon\)). Even with this refinement, the
adaptive route ratio-certified more fields and took less time over the
four pools. Figure~\ref{fig:assessment-prefix} gives the cumulative times
as predictors are added. At the first predictor both routes build a
witness and do the same node work. A first prefix of one in
Table~\ref{tab:full-reuse} reflects the measured times for this single
call. Witness reuse begins with the second predictor.

We repeated the FE distance test with the same base and enriched
reference fields used by the shared-witness route. The base distance
proved \(U\le\varepsilon\) on 59 fields (13 ratio-certified), proved 122
above tolerance and left 11 straddling (57 combined undecided).
Recomputing the distance for those 57 fields yielded 61 fields with
\(U\le\varepsilon\) (39 ratio-certified), 124 above tolerance and 7
straddling---still six fewer threshold decisions and ten fewer
ratio-certified fields than the shared witness with the same
references---at a median runtime of 364.90 s versus 265.06 s, because
distance quadrature also evaluates the FE gradient, whereas the energy
identity leaves the network integral unchanged. Retaining witnesses across
adaptive assessments with early stopping reproduced all 192 decisions
using 14,832 fewer nodes and lowered the median runtime from 252.06 s to
241.37 s (4.2\%, as quadrature dominates total cost); reuse was faster in
all three rounds, ahead on P1--P3 (22.25 vs.\ 26.86, 36.95 vs.\ 38.74,
44.35 vs.\ 49.14 s) and nearly tied on P4 (137.18 vs.\ 137.00 s).

\begin{resulttable}
\caption{Witness reuse at the same base precision. Times are medians over
three rounds and exclude further enrichment. The final column gives the first
sample size at which sharing was faster and remained faster at each later
sample size. The measured sizes were 1, 2, 4, 8, 16, 32 and 48.}\label{tab:full-reuse}
\begin{tabular}{@{}lrrrr@{}}\toprule
PDE & Fields & Cold (s) & Shared base (s) & First prefix \\ \midrule
P1 & 48 & 32.35 & 25.11 & 2 \\
P2 & 48 & 50.79 & 46.45 & 1 \\
P3 & 48 & 55.61 & 50.52 & 2 \\
P4 & 48 & 185.72 & 139.75 & 2 \\
\bottomrule\end{tabular}
\end{resulttable}

A floating $16\times16$ Gauss rule on each material estimated the distance
to the FE reference. It accepted 65 fields and rejected 127 on the absolute
threshold alone, in 3.51 s by the same timing convention. The intersected
strict intervals agreed on 190 fields, proved one false acceptance and left
one comparison unresolved. The false acceptance was the P1 resistance
checkpoint at Adam step 4,096. Its shared-witness lower bound was
$D>0.01505970$. An independent check of the sufficient decision bands is
given in Appendix~\ref{app:pool-protocols}.

\FloatBarrier
\subsection{Ordering predictors on the same physical problem}\label{sec:ranking}
For pairwise comparisons, equation~\eqref{eq:pair} eliminates the common exact
solution energy. We independently enclosed each physical functional with a
15-second, 2,048-panel budget per predictor and retained the last complete
enclosure at a limit. At each requested width we intersected all enclosures
obtained so far for that predictor. Only disjoint intervals establish a strict
order. A predictor remains a possible minimizer when its lower endpoint does not
exceed the smallest upper endpoint in its pool.

\begin{resulttable}
\caption{Pairs ordered by strict signs of the physical functional difference.
Columns give the counts at successive requested full widths. Possible best
counts the candidates remaining on each problem at the tightest request.}\label{tab:full-ranking}
\begin{tabular}{@{}lrrrrr@{}}\toprule
PDE & Pairs & $1/64$ & $10^{-3}$ & $10^{-4}$ & Possible best \\ \midrule
P1 & 1128 & 600 & 797 & 989 & 16 \\
P2 & 1128 & 688 & 845 & 935 & 19 \\
P3 & 1128 & 695 & 923 & 1011 & 15 \\
P4 & 1128 & 914 & 965 & 966 & 2 \\
\midrule
All four & 4512 & 2897 & 3530 & 3901 & \\
\bottomrule\end{tabular}
\end{resulttable}

\begin{figure}[!htb]\centering
\includegraphics[width=\linewidth]{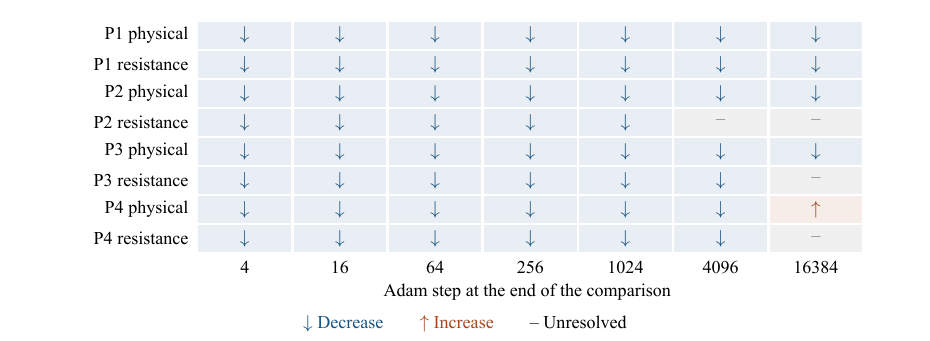}
\caption{Strict ordering of successive Adam checkpoints by their physical functional enclosures at requested width $10^{-4}$. Each column compares the iterate at the stated step with the one at the preceding recorded step, starting at step 1. A dash denotes overlapping intervals. No flux or PDE solve enters these comparisons.}\label{fig:checkpoint-orders}
\end{figure}

At the tightest request 190 of 192 integrals reached $10^{-4}$. One P4 field
reached the panel ceiling and another reached the time limit. Keeping both
fields in the comparison gave strict orders for 3,901 of 4,512 pairs
(Table~\ref{tab:full-ranking}). Each problem retained at least two possible
minimizers. For P4, tightening the requested width reduced the set of
possible minimizers from 19 to 3 and then to 2. Of the two remaining
fields, one had exhausted its integration budget. On P1--P3 the
smallest upper bounds on \(E^2\), obtained by adding the Fourier energy
bound, were \(4.48\), \(3.16\) and \(4.42\) in units of \(10^{-5}\).
The requested width \(10^{-4}\) thus exceeds the entire squared error
of a leading candidate on each of these problems. Of 56 pairs of successive
Adam checkpoints, 51 had a certified
decrease in continuous energy error, one an increase, and four overlapping
intervals (Figure~\ref{fig:checkpoint-orders}). The increase occurred on P4,
in physical coordinates, from step 4,096 to step 16,384.

On the 3,901 strictly ordered pairs, an independent two-mesh Gauss diagnostic
gave 1,760 agreeing signs, 35 opposite signs and 2,106 differences inside
its numerical uncertainty margin. The other 611 pairs had no strict order.
In 31 of the opposite signs the uniform rule missed a narrow gradient
peak of the same P4 network. Even 1,024 Gauss nodes per axis and material
missed it. In the remaining four pairs, on P3, 16 uniform panels per axis
restored the order. Splitting at the network transitions recovered all 35
strict orderings in floating arithmetic. Separate bounds from two
temperature traces straddling each peak gave \(F_f\ge673.41\) on P4, with
all 31 opposing upper bounds negative, and \(F_f\ge11.30\) on the four P3
comparators against an opposing upper bound below \(6.443\); see
Appendix~\ref{app:pool-protocols}.
The 192 integrator clocks summed to 194.35 s through the last request,
excluding process startup, diagnostics and pair enumeration. The
single-worker integration batch took 195.04 s and the separate diagnostic
batch took 10.38 s. These timings give the cost of ordering candidates within
each pool. The 252.06 s in Table~\ref{tab:full-assessment} paid for absolute
error decisions.

\subsection{Network width and depth at a fixed certification budget}\label{sec:scaling}
The scale study comprised 228 fields on the same four problems, with three
seeds per configuration. Twenty-four unregularized width-four networks also
occur in the assessment pool, giving 396 distinct weight files across the two
pools. Their verification runs in the scale study were timed separately.
Widths 4, 8, 16, 32 and 64 had two hidden
layers. For each width we used the physical and resistance coordinates without
regularization, and a resistance-coordinate variant penalizing the squared
Frobenius norm of the first weight matrix with coefficient $10^{-4}$. At depths
three and four we used widths 16 and 32 in resistance coordinates without a
penalty. Training used binary64 arithmetic with a 16-node Gauss rule per axis
on each material, 20,000 Adam steps and up to 500 L-BFGS iterations.
After freezing the coefficients as exact binary rationals, we ran the
physical-integral sweep and absolute-error verifier independently on each field.
Each started in a fresh process with nominal limits of 120 s and 16,384
active panels. The first sought the three widths of $F_f$. The second
combined a physical solution-energy interval with $F_f$ by
\eqref{eq:physical-absolute} and stopped on a decision or a budget limit.
Both used Proposition~\ref{prop:panel-integral} with
the finite-depth proof in Appendix~\hyperref[app:finite-depth]{\ref*{app:jets}}.

Of the 228 fields, 168 were trained on the local CPU and 60 on a Google
Colab Tesla T4. All 456 timed verification runs used the same Colab CPU
(Intel Xeon, 2.20 GHz). Fixed-mesh replay and the 228 per-field diagnostics
followed on that CPU. Appendix~\ref{app:scale-diagnostics} gives the timing
conventions and independent checks.

\begin{resulttable}
\caption{Width and depth of the frozen networks. Columns 4--6 count
physical functional integrals reaching successive width targets. The last
four decompose the independent absolute-error run into one-sided passes
($U\le\varepsilon$), their ratio-certified subset ($U\le2D$), rejections
($D>\varepsilon$) and intervals straddling $\varepsilon$; combined
undecided counts under~\eqref{eq:decide} are
$(U\le\varepsilon)-(U\le2D)+\text{Strad.}$}\label{tab:full-scaling}
\footnotesize
\setlength{\tabcolsep}{0pt}
\begin{tabular*}{\linewidth}{@{}l@{\extracolsep{\fill}}rrrrrrrrr@{}}\toprule
Depth & Width & Fields & $1/64$ & $10^{-3}$ & $10^{-4}$ & $U\le\varepsilon$ & \& $U\le2D$ & $D>\varepsilon$ & Strad. \\ \midrule
2 & 4 & 36 & 36 & 36 & 36 & 20 & 20 & 16 & 0 \\
2 & 8 & 36 & 36 & 36 & 36 & 21 & 21 & 15 & 0 \\
2 & 16 & 36 & 36 & 36 & 36 & 21 & 21 & 15 & 0 \\
2 & 32 & 36 & 36 & 33 & 32 & 24 & 24 & 12 & 0 \\
2 & 64 & 36 & 28 & 25 & 22 & 20 & 19 & 8 & 8 \\
3 & 16 & 12 & 11 & 10 & 9 & 7 & 3 & 1 & 4 \\
3 & 32 & 12 & 9 & 6 & 3 & 0 & 0 & 1 & 11 \\
4 & 16 & 12 & 9 & 6 & 3 & 2 & 1 & 0 & 10 \\
4 & 32 & 12 & 0 & 0 & 0 & 0 & 0 & 0 & 12 \\
\midrule
All & & 228 & 201 & 188 & 177 & 115 & 109 & 68 & 45 \\
\bottomrule\end{tabular*}
\end{resulttable}

The absolute test proved $U\le\varepsilon$ on 115 fields---109 also
satisfying $U\le2D$ and six meeting the one-sided tolerance only (four at
depth three, width 16; five of the six with $D=0$)---proved 68 above
tolerance, and left 45 straddling $\varepsilon$ (51 combined undecided
under \eqref{eq:decide}). The width test reached $10^{-4}$ on 177 fields
(Table~\ref{tab:full-scaling}). The two groups of 177 differ. Eleven fields
were proved above tolerance although their independent width runs did not reach
$10^{-4}$, and eleven attained that width but had undecided absolute error.
Among the largest networks by parameter count (two layers of width 64,
4,417 parameters), 22 of 36 attained $10^{-4}$. At four layers of width 32,
none of the twelve reached even $1/64$ and all twelve absolute errors
were undecided. Each procedure exhausted its time allowance on 51 of 228
fields and returned its last complete enclosure.

Of the 228 binary64 estimates of $F_f$ on the Gauss grid used in
training, 53 fell below the rigorous interval for the continuous
functional, 175 lay inside and none exceeded the upper endpoint. Thus
the training grid underestimated the continuous Ritz functional for
at least 53 frozen fields. The effect of changing the training grid
was not measured.

The first-layer penalty reduced the largest first-layer row norm in all 60
matched resistance-coordinate pairs. By \eqref{eq:pair} it also reduced the
true energy error in eleven pairs, increased it in 22 and left 27 orders
unresolved. Both integrals reached $10^{-4}$ in 56 pairs. On this subset
the median penalized-to-unpenalized ratios were 0.145 for time and 0.116
for active panels. Of the 44 pairs with a faster penalized integral, 21
had a larger error and 23 had unresolved order. Ten of the eleven error
reductions occurred among the twelve slower joint successes. The eleventh
was the width-32 pair on P4 described below.

At the low right conductivity of P4, six of 57 fields were certified.
All six used two hidden layers and resistance coordinates, and five used
the penalty. For width 32 and seed zero the unpenalized network had
$D>1.847$. Its penalized partner met the ratio condition with $U<0.01472$.
Their physical functional difference proved a reduction of more than
5.514 in squared energy error. The unpenalized integral missed $10^{-4}$.

\begin{figure}[!htb]\centering
\includegraphics[width=\linewidth]{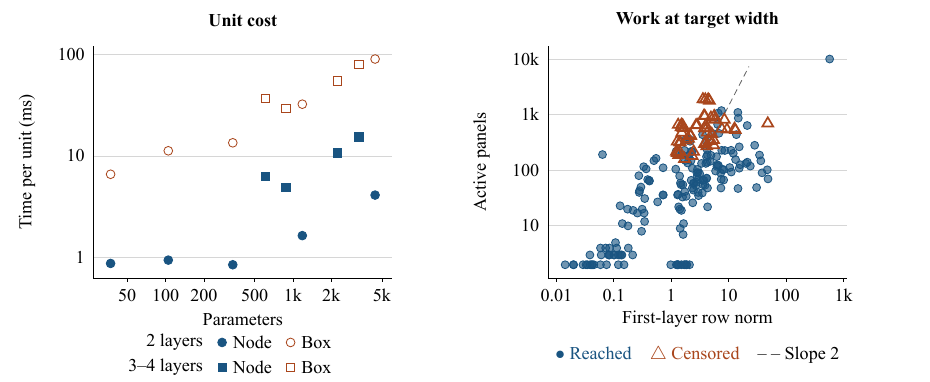}
\caption{Left, median time per node of a panel sum and per derivative-bound box. Circles denote two hidden layers and squares three or four. Right, active panels against the largest Euclidean norm of a first-layer weight row. Filled points reached width $10^{-4}$. Open triangles show the active mesh at a budget stop. The dashed segment has slope two on logarithmic axes.}\label{fig:scaling-relations}
\end{figure}

At width 32 the median ratio of the bound on an initial panel's twelfth
Taylor coefficient to its largest sampled magnitude was $4.81\times10^8$ at depth two,
$2.48\times10^{15}$ at depth three and $2.35\times10^{20}$ at depth four
(Appendix~\ref{app:scale-diagnostics}). For a remainder proportional to
$h^{12}$, the depth-two to depth-four increase alone would require a
$9.4$-fold reduction in $h$ at fixed sampled coefficient. The unit costs
also changed. The two-layer node evaluator propagates fixed-point centers
with error bounds, and the deeper evaluator propagates signed intervals.
Median node times by architecture ranged from 0.85 to 4.12 ms at depth two
and from 4.90 to 15.44 ms at depths three and four
(Figure~\ref{fig:scaling-relations}).

\subsection{Integration cost at matched enclosure widths}
\label{sec:matched-widths}
\newcommand{\primaryStressTimes}{0.33--0.52}
\newcommand{\primaryBudgetRows}{%
$1/8$ & 17/24 & 24/24 & 4/6 & 6/6 \\
$1/64$ & 13/24 & 24/24 & 1/6 & 6/6 \\
$10^{-3}$ & 0/24 & 24/24 & 0/6 & 4/6 \\
$10^{-4}$ & 0/24 & 24/24 & 0/6 & 4/6 \\
}
\newcommand{\raisedBudgetRows}{%
$1/8$ & 4/4 & 4/4 & 25/26 & 26/26 & 29/30 & 30/30 \\
$1/64$ & 3/4 & 4/4 & 18/26 & 26/26 & 21/30 & 30/30 \\
$10^{-3}$ & 0/4 & 2/4 & 9/26 & 26/26 & 9/30 & 28/30 \\
$10^{-4}$ & 0/4 & 2/4 & 0/26 & 26/26 & 0/30 & 28/30 \\
}
\newcommand{\raisedStressRows}{%
Constant, $s$ & 0.006018 & 0.015597 \\
Reciprocal, $x$ & 0.060026 & 0.015499 \\
}
\newcommand{\raisedEndRows}{%
Leaf ceiling & 0 & 0 \\
Time limit & 30 & 2 \\
}
\newcommand{\tightBudgetRows}{%
Constant, $s$ & Public & 198,398 & 0 & 34.699 & 35.189 \\
 & Hermite & 94 & 2,592 & 0.332 & 0.739 \\
Reciprocal, $x$ & Public & 266,106 & 0 & 40.832 & 41.319 \\
 & Hermite & 24 & 720 & 0.241 & 0.524 \\
}
\newcommand{\parentRatios}{104.6 and 169.7}
\newcommand{\parentColdRatios}{47.6 and 78.8}

We adapted the smooth-PDE kernel of Gr\"undler, Maibaum and
Petersen~\cite{grundler,upstream} to enclose the same signed functional
\(F_f(v)\) as Hermite on the same frozen weights, with the physical
load on both materials. A public box evaluation encloses the density over
a whole rectangle. Hermite bounds the remainder on a rectangle and uses
36 point evaluations when a panel sum is required. Table~\ref{tab:attainment}
counts targets reached in the first prespecified 15 s, 2,048-leaf
sweep on each of the 24 trained networks and the six controlled
perturbations described in Appendix~\ref{app:budget-study}.

The public kernel was faster by median time on jointly attained coarse
targets. At \(1/64\), for example, its 13 jointly successful trained
inputs took 0.088 s versus 0.201 s for Hermite. At \(10^{-3}\) and
\(10^{-4}\) all 30 public sweeps stopped at the leaf ceiling. On the six
perturbations they used \primaryStressTimes{} s, below 3.5\% of the time
allowance. Hermite reached \(10^{-4}\) on all 24 trained fields and
four perturbations. Its medians on the trained fields were 38 active
panels, 74 remainder boxes and 2,088 point evaluations. Both combined
width-and-steepness perturbations timed out after reaching \(1/64\).

\begin{resulttable}[H]
\caption{Primary sweeps with a 15 s time limit and 2,048 active leaves.
Fractions count inputs attaining each full width. Every public-method
miss in the last two rows occurred at the active-leaf limit.}
\label{tab:attainment}
\begin{tabular}{lrrrr}
\toprule
& \multicolumn{2}{c}{Trained networks} & \multicolumn{2}{c}{Perturbed networks}\\
\cmidrule(lr){2-3}\cmidrule(lr){4-5}
Target width & Public boxes & Hermite & Public boxes & Hermite\\
\midrule
\primaryBudgetRows
\bottomrule
\end{tabular}
\end{resulttable}

At the same 15 s limit, raising the common ceiling to 131,072 leaves
allowed the public method to reach \(10^{-3}\) on nine inputs. All
30 public runs exhausted their time at \(10^{-4}\).
Table~\ref{tab:raised-budget} separates the two post hoc measurement
batches and reports the last widths for the two combined perturbations.
On two smooth parents chosen for a separate comparison, both methods
attained \(10^{-3}\) at a higher budget
(Table~\ref{tab:tight-pairs}). Differences in language, arithmetic
precision and subdivision affect these method timings.

\section{Discussion}\label{sec:discussion}

\paragraph{Scope and cost}
The cost of a certificate depends on what must be returned. In the original
resistance-coordinate batch, direct two-patch \(p\)-adaptive finite
elements delivered twelve fields within tolerance in 4.85 seconds.
Testing the twelve supplied fields and replacing the four failures took
20.49 seconds. For a pool of supplied fields, sharing the same base
witnesses saved construction time at identical endpoints on all four
problems, cutting cold fixed-witness runtime by 17.6\% (321.75 to
265.06 s). Allowing one witness refinement added seven ratio-certified
fields. Separating tolerance attainment (\(U\le\varepsilon\)) from the
factor-two sharpness check (\(U\le2D\)) shows that at matched witness
precision the energy identity resolved 191 one-sided threshold checks
(49 ratio-certified) in 265.06 s, versus 185 (39 ratio-certified) in
364.90 s for FE distance (Table~\ref{tab:full-assessment}). Adding
witness reuse to adaptive integration preserved all 191 decisions while
lowering the median runtime from 252.06 to 241.37 s (4.2\%), because
network quadrature accounts for roughly 98\% of total runtime. Moreover,
since ratio-two acceptance forces \(\|u-z\|_A\le\sqrt{3}\,E/2<E\),
absolute certification requires first building a witness more accurate
than the candidate itself. Witness-free pairwise ranking~\eqref{eq:pair}
is therefore the primary task that avoids solving the PDE, as highlighted
by the 35 flipped floating-point comparisons in Section~\ref{sec:ranking}.
At the tightest request, each of the four pools still retained more than
one possible minimizer.

There are two sources of difficulty in an absolute decision. For a very
accurate field, the physical functional nearly cancels the exact solution
energy, so even a small absolute width can be too large to establish a
relative bound; at tighter relative tolerances (such as 0.1\%--1\% of
\(\|u\|_A\)), this cancellation demands integral widths scaling with
\(E^2\). At zero error the ratio test requires a zero upper endpoint.
Integration alone also becomes expensive for some networks. At width 64
and depth two, 22 of 36 fields reached integral width \(10^{-4}\). At depth
four and width 32, none of twelve reached even \(1/64\). A deadline leaves
a valid enclosure wherever refinement stops. Its width then limits what
can be inferred about that field. Theorem~\ref{thm:sharpness} gives no
uniform work estimate in the contrast, the weights or the error.

P2 and P4 have the same interface and load. Reducing the right
conductivity from \(40\) to \(1/40\) increases the solution energy.
The Fourier check gives
\(\|u\|_A\) of about \(0.0465\) and \(0.3060\), respectively.
The absolute tolerance \(0.015\) therefore corresponds to relative
tolerances of about \(32\%\) on P2 and \(4.9\%\) on P4.
All eight original fields at \(\kappa=1/40\) were proved above tolerance.
On the previously studied reciprocal-load problem P4, six of the 57 fields
in the size study were certified. The matched pairs in
Section~\ref{sec:scaling} show why ease of integration and accuracy must be
measured separately. Among the 44 pairs for which the first-layer penalty
reduced the time to the same integral width, the penalized field had
strictly larger energy error in 21. The bounds left the error ordering open
in the other 23. The eleven certified error reductions occurred instead
among ten slower joint successes and one P4 pair whose unpenalized
integral did not reach width \(10^{-4}\).

\paragraph{Extensions}
The single-integral argument in Theorem~\ref{thm:certificate} extends
to other symmetric coercive diffusion problems when one can construct a
conforming temperature, a flux in balance with the approximate load and
a dual-norm bound on the load error. Proposition~\ref{prop:panel-integral}
applies on reference rectangles with the stated derivative bounds.
On a curved interface a fitted map and its Jacobian would also need
validated bounds, and piecewise fluxes would have to match their normal
traces on the mapped faces. Local \(H(\mathrm{div})\) reconstructions
\cite{cai,ern} offer an alternative to the two polynomial patches used
here. In three dimensions the integration would also require
through-cell derivative bounds in a third direction. In the present
geometry the resistance coordinate enforces flux continuity for any
weights. Cusp-capturing networks can represent discontinuous derivatives
on more general interfaces \cite{tseng}. The factor \(\sqrt R\) in
\eqref{eq:load} uses a slice Poincar\'e inequality for \(a=a(x)\), and
the Chebyshev residual uses the particular reciprocal source. Validated bounds for the transformed load would also be needed on another geometry.
For deeper networks, replacing the nonnegative per-layer majorants in
Appendix~\ref{app:jets} with signed-interval Taylor arithmetic---or with
Taylor models \cite{makinoberz}---could retain cross-neuron cancellation
and delay shrinkage of the majorant recurrence's radius of convergence,
while lower or adaptive Hermite orders (\(n\in\{2,3,4,6\}\)) would curb
twelfth-power amplification at depths three and four. Implementing the
inner quadrature kernel in compiled C++/MPFR and benchmarking against
high-order validated integrators such as complex-ball Gauss--Legendre
quadrature or Petras's self-validating rules \cite{petras} would separate
algorithmic order from language and precision overhead. On general
geometries with curved interfaces or multimaterial corners, local
\(H(\mathrm{div})\) equilibrated reconstructions on simplicial or
quadrilateral meshes \cite{cai,ern} would replace the two-patch global
polynomial witnesses.

\section*{Guide to the appendices}
\phantomsection\addcontentsline{toc}{section}{Guide to the appendices}
Appendix~\ref{app:witness} derives the two endpoint identities, the load
correction and the refinement theorem. It also gives the bounds obtained
from a finite element reference field in Appendix~\ref{app:distance}.
Appendix~\ref{app:quadrature} follows the error from the stored nodes to
the final sum, including the finite-depth proof in
Appendix~\hyperref[app:finite-depth]{\ref*{app:jets}}.
Appendix~\ref{app:experiments} gives the experimental protocols and
independent checks. The pool records in Appendix~\ref{app:pool-protocols}
and the size diagnostics in Appendix~\ref{app:scale-diagnostics} supplement
the original per-problem results and integration-budget comparisons.

\paperappendices
\section{Energy identities, witness construction and convergence}\label{app:witness}

\subsection{Primal and complementary energy identities}\label{app:primal-dual}
\begin{proof}[\normalfont\bfseries Proof of Theorem~\ref{thm:certificate}]
Let \(C_n=\|u_n\|_A^2\) and \(E_n=\|u_n-v\|_A\).\ For every
\(w\in V\) we have \(A(u_n,w)=(f_n,w)\). Expanding the
square twice, at \(w=v\) and at \(w=z\), gives
\begin{equation}
 E_n^2= C_n+F_n(v),\qquad
 C_n-P=\|u_n-z\|_A^2.                                        \label{eq:temp-id}
\end{equation}
The flux balance gives \((q,\nabla w)=(f_n,w)\) for all \(w\in V\).\ Indeed
this is the definition of the distributional divergence for
compactly supported smooth \(w\), and it extends by density in \(V\).
In particular, at \(w=u_n\),
\((q,\nabla u_n)=(f_n,u_n)=C_n\). Consequently
\begin{equation}
 \|q-a\nabla u_n\|_{a^{-1}}^2
   =J-2(q,\nabla u_n)+C_n=J-C_n .                            \label{eq:flux-id}
\end{equation}
Equations \eqref{eq:temp-id} and \eqref{eq:flux-id} give
\[
 E_n^2-\{F_n(v)+P\}=\|u_n-z\|_A^2,\qquad
 \{F_n(v)+J\}-E_n^2=\|q-a\nabla u_n\|_{a^{-1}}^2.
\]
The right sides are nonnegative. The enclosure of \(F_n(v)\)
therefore gives \(F^-+P\le E_n^2\le F^++J\). The additional lower
bound \(0\le E_n^2\) proves \(\ell\le E_n^2\le h\) with \(h\ge0\).
Replacing \(w\) by \(z\) in the flux balance also yields
\[
 \int_\Omega |q-a\nabla z|^2/a
   = J-2(q,\nabla z)+\|z\|_A^2 = J-P.
\]
Splitting the integral at the interface proves \eqref{eq:gap}.

Subtract the two weak equations and test with \(w=u-u_n\).
Then \(\|w\|_A^2=(f-f_n,w)\le\delta_n\|w\|_A\) by
\eqref{eq:oscillation}. For \(\|w\|_A>0\) division gives
\(\|w\|_A\le\delta_n\), and the same bound holds at zero.
The triangle inequality in both directions yields
\(|E-E_n|\le\|u-u_n\|_A\). Substitution of
\(\sqrt{\ell}\le E_n\le\sqrt h\) now gives \eqref{eq:endpoints}.
\end{proof}

The two adjustable widths have the same units as \(E_n^2\).
For \(0\le\ell\le h\), one has
\(\sqrt h-\sqrt\ell\le\sqrt{h-\ell}\), by squaring the inequality
\(\sqrt h\le\sqrt\ell+\sqrt{h-\ell}\).
Since \(h-\ell\le W_F+G_W\), outward rounding of each square root to
\(b\) fractional bits gives the useful bound
\begin{equation}
 U-D\le \sqrt{W_F+G_W}+2\delta_n+2^{1-b}.                     \label{eq:width-budget}
\end{equation}
Here \(\delta_n\) denotes the upper bound actually used.
When \(\delta_n=0\), the implementation compares the rational
squared endpoints directly and the square-root rounding term can
be dropped. Equation~\eqref{eq:width-budget} explains why a narrow
functional enclosure alone need not decide a close case.

\subsection{An explicit bound for the reciprocal physical load}\label{app:data}
At \(\xi=-2\) the numerator of \eqref{eq:load} vanishes, and
\(T_{n+1}(-2)\ne 0\). The factor theorem proves exact divisibility
by \(2+\xi\) over the rational numbers. For \(\xi\in[-1,1]\) one
has \(2+\xi\ge1\) and \(|T_{n+1}(\xi)|\le1\), so that
\[
 |f-f_n|=\frac{|T_{n+1}(\xi)|}{(2+\xi)|T_{n+1}(-2)|}
       \le b_n,\qquad b_n=|T_{n+1}(-2)|^{-1}.
\]
The recurrence \(T_{m+1}(x)=2xT_m(x)-T_{m-1}(x)\), with
\(T_0=1,T_1=x\), gives
\begin{equation}
 |T_m(-2)|=\tfrac12\{(2+\sqrt3)^m+(2-\sqrt3)^m\}.            \label{eq:cheb}
\end{equation}
Thus \(b_n\to0\). For almost every \(x\), the slice
\(\phi(x,\cdot)\) of \(\phi\in V\) has zero endpoint values.
Apply the interval Dirichlet Poincar\'e inequality to this slice,
multiply by \(a(x)\), and integrate in \(x\). This gives
\(\|\sqrt a\,\phi\|_{L^2}\le\pi^{-1}\|\sqrt a\,\partial_y\phi\|_{L^2}\).
Together with Cauchy--Schwarz and \(\int_\Omega a^{-1}=R\),
\[
 |(f-f_n,\phi)|
 \le \|(f-f_n)/\sqrt a\|_{L^2}\,\|\sqrt a\,\phi\|_{L^2}
 \le b_n\sqrt R\,\pi^{-1}\|\phi\|_A
 \le \delta_n\|\phi\|_A .
\]
Replacing \(\sqrt R\) by a dyadic upper bound in \eqref{eq:load}
retains this inequality. Even if its precision is fixed, it multiplies
\(b_n\) and hence yields a correction tending to zero for fixed \(a\).
Equation~\eqref{eq:cheb} also exhibits a cost of material contrast.
For fixed \(\alpha\) and a fixed positive budget for the stated
\(\delta_n\), one has \(\sqrt R\asymp\kappa^{-1/2}\) as
\(\kappa\downarrow0\), while \(b_n\asymp(2+\sqrt3)^{-(n+1)}\).
The smallest degree meeting this particular bound is therefore
\(\log(1/\kappa)/(2\log(2+\sqrt3))+O(1)\).

\subsection{Admissible polynomial witnesses and exact moments}\label{app:trial}
On material \(K_i\), let \(Q_{p_i}\) denote the pullback under the
affine rectangle map of polynomials of degree at most \(p_i\)
in each variable. The temperature space uses these polynomials
with zero exterior trace. The stream-function space uses the same
polynomials with free exterior trace. Both spaces use a single
interface trace in \(y\) of degree at most \(\min(p_L,p_R)\).
One scalar gauge removes the additive constant of a discrete stream
function. The implementation sets its value at the lower left corner
to zero, which is well defined for a continuous polynomial field.

For \(\psi_h\) in the stream space define a rotation
\(\mathrm{curl}\,\psi_h=(\partial_y\psi_h,-\partial_x\psi_h)\), and set
\begin{equation}
 q_{0,n}=\left(-\int_\alpha^x f_n(\xi,y)\,d\xi,0\right),
 \qquad q=q_{0,n}+\mathrm{curl}\,\psi_h .                      \label{eq:lift}
\end{equation}
On each open material \(-\mathrm{div}\,q=f_n\) by the fundamental
theorem of calculus and commutation of mixed derivatives.
The normal component of the lift vanishes at the interface. The
normal component of the rotation in the common positive \(x\)
direction is the derivative in \(y\) of the shared polynomial trace,
so it has the same value on both sides. Integrating against a smooth
compactly supported test function on the two rectangles now cancels
the two interface boundary terms. This proves distributional balance
on \(\Omega\). Both \(q\) and its divergence are in \(L^2\), as
required in Theorem~\ref{thm:certificate}.

The projected temperature maximizes \(P\) and the projected flux
minimizes \(J\) in their respective spaces. By \eqref{eq:temp-id}
and \eqref{eq:flux-id} these are precisely the best energy
approximations to \(u_n\) and \(a\nabla u_n\). Setting their first
variations to zero gives
\[
 A(z,z')=(f_n,z'),\qquad
 \int_\Omega a^{-1}\mathrm{curl}\,\psi_h\cdot\mathrm{curl}\,\psi'
    =-\int_\Omega a^{-1}q_{0,n}\cdot\mathrm{curl}\,\psi'
\]
for all test coefficients in the corresponding spaces. Both matrices
are positive definite, by the zero temperature trace or by fixing
the stream constant. Rational geometry and polynomial data give
rational entries. Integrals of every monomial on an affine reference
square reduce to
\(\int_0^1\int_0^1 t^i y^j\,dt\,dy=1/[(i+1)(j+1)]\).
Consequently rational linear solves realize the exact minimizers.
For speed the finite-budget method may instead use rounded coefficients
from iterative solves, followed by exact evaluation of the moments
in \eqref{eq:scores}. Because the basis enforces the traces and
\eqref{eq:lift} enforces balance, these coefficients still give valid
certificates.

For local enrichment let \(P_K,J_K\) be the respective terms of
\eqref{eq:scores} integrated over \(K\). Patchwise integration by
parts gives \(\int_K q\cdot\nabla z=\int_K f_n z+
\int_{\partial K} zq\cdot n_K\). Thus
\[
 g_K=\int_K |q-a\nabla z|^2/a
    =J_K-P_K-2\int_{\partial K} zq\cdot n_K .
\]
The exterior term vanishes and the two interface terms cancel in
the sum. Each \(g_K\) is a nonnegative squared defect which can
guide local degree increases. For the directly delivered finite
element temperature, \eqref{eq:temp-id}--\eqref{eq:flux-id} give
\(\|u_n-z\|_A^2\le J-P\). The physical temperature therefore satisfies
\(\|u-z\|_A\le\sqrt{J-P}+\delta_n\), a bound computable without a
neural integral.

\subsection{Convergence under unrestricted refinement}\label{app:density}
\begin{proof}[\normalfont\bfseries Proof of Theorem~\ref{thm:sharpness}]
We first establish density of the fitted polynomial spaces.
For fixed \(a\), both weighted gradient norms are equivalent to the
ordinary \(L^2\) gradient norm. Every \(z\in V\) has approximants in
\(C^\infty_c(\Omega)\), by the definition of \(H^1_0\). Every
\(\psi\in H^1(\Omega)\) can be approximated in \(H^1\) by smooth
functions on the closed square, by reflection across its sides and
mollification. For each smooth approximant take its tensor Bernstein
polynomial of degree \(p\) on the whole square. These polynomials
converge together with their first derivatives uniformly. Indeed
their values are binomial averages of grid values. Their first
derivatives are binomial averages of \(p\) times adjacent grid
differences, which converge uniformly to the corresponding grid
derivatives by uniform continuity. Concentration of the binomial
weights (variance at most \(1/(4p)\) in either normalized
coordinate) then gives the stated uniform convergence.
On an edge the value polynomial averages only data on that edge,
so a zero exterior trace is preserved. Restricting the same
polynomial to the two materials automatically matches the interface
trace. With \(p=\min(p_L,p_R)\) this construction belongs to the
fitted spaces. Subtracting a discrete stream polynomial's corner
value fixes its gauge without changing its gradient. This proves
density for the norms needed here.

We next construct a stream potential for the flux correction.
Let \(q_0\) be the lift \eqref{eq:lift} for \(f\) itself. It is in
\(L^2(\Omega)^2\) and \(-\mathrm{div}\,q_0=f\) by integration in \(x\).
Set \(\sigma=a\nabla u-q_0\).
Then \(\sigma\in L^2(\Omega)^2\) and \(\mathrm{div}\,\sigma=0\) in distributions.
For clarity, a stream potential exists at this regularity. Write
\(r=(-\sigma_2,\sigma_1)\), so \(\partial_xr_2=\partial_yr_1\).
Choose \(\rho\in C^\infty_c(0,1)\) of integral one. For
\(w\in L^2(\Omega)\) denote its weighted horizontal average by
\(\langle w\rangle(y)=\int_0^1 \rho(x)w(x,y)\,dx\), and put
\[
 H(x,y)=\int_0^x r_1(t,y)\,dt,\qquad
 \psi(x,y)=H(x,y)-\langle H\rangle(y)
              +\int_0^y\langle r_2\rangle(t)\,dt .
\]
All terms lie in \(L^2(\Omega)\) by Cauchy--Schwarz, and
\(\langle\psi\rangle(y)=\int_0^y\langle r_2\rangle(t)\,dt\) is absolutely
continuous with weak derivative \(\langle r_2\rangle\in L^2(0,1)\). We
have \(\partial_x\psi=r_1\) in distributions. For the distribution
\(g=\partial_y\psi-r_2\), we have
\(\partial_x g=\partial_y r_1-\partial_x r_2=0\). Define its weighted
horizontal average in \(\mathcal{D}'(0,1)\) by
\(\langle g\rangle(\chi):=g(\rho\otimes\chi)\) for
\(\chi\in C^\infty_c(0,1)\), where
\((\rho\otimes\chi)(x,y)=\rho(x)\chi(y)\). By Fubini's theorem and
integration by parts,
\(g(\rho\otimes\chi)=-\int_0^1\langle\psi\rangle(y)\chi'(y)\,dy
-\int_0^1\langle r_2\rangle(y)\chi(y)\,dy=0\),
so \(\langle g\rangle=0\) in \(\mathcal{D}'(0,1)\). For any
\(\varphi\in C^\infty_c(\Omega)\), set
\(\chi_\varphi(y)=\int_0^1\varphi(t,y)\,dt\in C^\infty_c(0,1)\). Then
\(\Phi(x,y)=\int_0^x\{\varphi(s,y)-\rho(s)\chi_\varphi(y)\}\,ds\)
lies in \(C^\infty_c(\Omega)\) and satisfies
\(\partial_x\Phi=\varphi-\rho\otimes\chi_\varphi\), giving
\(g(\varphi)=-(\partial_x g)(\Phi)+\langle g\rangle(\chi_\varphi)=0\).
Thus \(\psi\in H^1(\Omega)\) and \(\mathrm{curl}\,\psi=\sigma\).
This argument makes no assumption on second derivatives of the
true temperature at the interface.

We can now bound the errors of both polynomial witnesses.
Consider levels \(j\) with \(\min(p_L,p_R)\ge j+2\), with
\(n=j+4\) for the reciprocal source, and exact witness solves.
For the constant source keep \(f_n=f\). Let \(Z_j,\Psi_j\)
denote the corresponding temperature and stream spaces. Best
approximation and \(\|u-u_n\|_A\le\delta_n\) give
\[
 \|u_n-z_j\|_A\le\delta_n+\inf_{z_h\in Z_j}\|u-z_h\|_A .
\]
For the complementary error, insert \(a\nabla u\) and
\(q_0+\mathrm{curl}\,\psi_h\) before minimizing to get
\begin{align*}
 \|a\nabla u_n-q_j\|_{a^{-1}}
 &\le \delta_n+\|q_{0,n}-q_0\|_{a^{-1}}\\
 &\quad+\inf_{\psi_h\in\Psi_j}
          \|\mathrm{curl}(\psi-\psi_h)\|_{a^{-1}} .
\end{align*}
The lift difference is zero for the constant source. For the
reciprocal source its pointwise magnitude is at most
\(b_n|x-\alpha|\), so its weighted norm is at most
\(b_n(\int_\Omega (x-\alpha)^2/a)^{1/2}\to0\).
Both infima tend to zero by density. Consequently the two gaps in
\eqref{eq:temp-id} and \eqref{eq:flux-id} tend to zero, and
\(G_{W,j}=J_j-P_j\to0\).

It remains to control the network integral as the witnesses are refined.
At fixed \(j\) the projected load is polynomial and the network is
smooth on each closed material rectangle. Thus the uniform
refinement bound proved in Appendix~\ref{app:quad-limit} applies:
with \(2\cdot4^k\) panels at level \(k\) and \(b\) fractional bits,
the width is at most \(C_j(2^{-k}+2^{-12k}+(4^k+b)2^{-b})\).
The term \(b2^{-b}\) allows for the digit products in the finite-depth
interval evaluation. The archived two-layer continuation uses the
fixed-point center bound and needs only \(4^k2^{-b}\) for rounding.
Increase \(b\)
from \(64+j\) by at least one third of its
current value at each inner level. The bound tends to zero for
each fixed \(j\), even though its constant can grow with \(j\).
The inner loop can therefore stop after finitely many refinements
at the first checked width \(W_F\le 2^{-8-j}\). This produces a
sequence of finite outer stages in the unbounded-arithmetic model.

Finally \(W_F\to0\), \(G_{W,j}\to0\) and \(\delta_n\to0\).
The outer computation uses the final inner precision \(b\ge64+j\) for
both outward square roots in \eqref{eq:endpoints} when \(\delta_n>0\).
Their contribution \(2^{1-b}\) in \eqref{eq:width-budget} therefore
tends to zero as \(j\) increases.
By \eqref{eq:width-budget}, \(U_j-D_j\to0\). Reliability gives
\(D_j\le E\le U_j\) at every stage, so both endpoints tend to \(E\).
When \(E>0\), eventually \(D_j>0\) and \(U_j/D_j\to1\).
For a fixed \(\beta>1\) this implies \(U_j\le\beta D_j\) after
finitely many stages, which proves the claim.
\end{proof}

\subsection{Distance to a fitted finite element field}\label{app:distance}
The FE distance comparison in Table~\ref{tab:full-assessment} starts
with a fitted field \(z_h\) and a verified bound
\(\|u-z_h\|_A\le\eta\) for the physical load. The reference solve
in the original comparison requests \(\eta\le\varepsilon/4\).
The matched comparison uses the shared base and enriched fields
of Section~\ref{sec:assessment}. Each calculation uses the attained
error bound even if the reference solve reaches its degree limit.
On a material strip \(t_0\le t\le t_1\), write
\(Z(t,y)=z_h(x(t),y)\), \(b=t_1-t_0\) and \(\lambda=dx/dt\).
The integral for the squared distance to the predictor is
\[
 d_h^2=\|v-z_h\|_A^2=
 \sum_{\rm strips}\int
 \left[\frac{a}{\lambda}(W_t-Z_t)^2+
                   a\lambda(W_y-Z_y)^2\right]\,dt\,dy .
\]
To apply Proposition~\ref{prop:panel-integral}, first express the
polynomial gradients \(Z_t,Z_y\) in the coordinates
\(\xi=(t-t_0)/b,\ y\). In these coordinates \(Z_t\) includes the
factor \(1/b\). If a gradient component has tensor Bernstein
coefficients \(c_{ij}\) and degree \(p\) in \(\xi\), its \(k\)th
\(\xi\)-derivative divided by \(k!\) has coefficients
\(\binom{p}{k}\Delta_\xi^k c_{ij}\). This follows by differentiating
the Bernstein basis \(k\) times. The largest absolute coefficient
bounds the polynomial on the strip since the basis is nonnegative
and sums to one. For the normalized direction on a panel multiply
this bound by \((h_1/b)^k\), using \(h_2^k\) for the corresponding
\(y\)-derivative. Orders above the polynomial degree vanish.

Adding the polynomial and network gradient majorants bounds each
gradient difference. Because nonnegative majorants are summed without
exploiting sign cancellation between \(W\) and \(Z\), the resulting
FE-distance remainder radii can be somewhat looser than the true
difference derivatives. Their self-convolutions bound its square over the
panel, giving both derivative terms of \eqref{eq:panel-radius}.
At the nodes the code evaluates the gradient polynomials by outward
interval Horner arithmetic, subtracts them from the network gradient
intervals and squares the differences. Summation with the positive
metric and quadrature weights and addition of the panel radii give
\(l_h\le d_h^2\le h_h\), with \(l_h\) clipped at zero. The triangle
inequality in both directions then gives
\[
 \max\{0,\sqrt{l_h}-\eta\}\le \|u-v\|_A
              \le \sqrt{h_h}+\eta .
\]
The reference radius and upper root are rounded up and the lower root
is rounded down. The verifier squares the resulting nonnegative bounds
before applying \eqref{eq:decide}.

\section{Validation of the network integrals}\label{app:quadrature}

\subsection{Hermite interpolation at the stored rational nodes}
\label{app:hermite}
In the six-point rule used in the experiments the ordered nodes are
\(z_j=m_j/2^{40}\), with numerators
\[
\begin{array}{rrr}
37125277181,&186252109481,&418573529034,\\
680938098742,&913259518295,&1062386350595 .
\end{array}
\]
For any \(n\) distinct interior nodes write
\(\ell_j(z)=\prod_{k\ne j}(z-z_k)/(z_j-z_k)\) and
\(\omega(z)=\prod_{j=1}^n(z-z_j)\). Set
\[
 p_j(z)=(1-2\ell'_j(z_j)(z-z_j))\ell_j(z)^2,\qquad
 d_j(z)=(z-z_j)\ell_j(z)^2 .
\]
At \(z_k\), the pairs of values and derivatives of \(p_j,d_j\) are
\((\delta_{jk},0)\) and \((0,\delta_{jk})\), respectively. Thus
\(\mathcal{H}g=\sum_j[p_jg(z_j)+d_jg'(z_j)]\) interpolates \(g,g'\)
there. It has degree at most \(2n-1\). Uniqueness follows because a
polynomial of this degree with double zeros at all \(n\) nodes vanishes.
Define rational constants
\[
 A_j=\int_0^1p_j,\qquad b_j=\int_0^1d_j,\qquad
 b_*=\sum_j|b_j|,\qquad H_*=\int_0^1\omega^2.
\]
For rational nodes each integral is obtained by replacing each monomial
\(z^k\) by \(1/(k+1)\). In particular \(\sum_j A_j=1\) by exactness on
constants. The implementation checks the sum and \(A_j>0\) exactly.
For the listed nodes \(b_*\) is approximately \(3.2143\times10^{-13}\)
and \(H_*\) approximately \(9.0097\times10^{-8}\). The panel radii use
the unrounded rationals. If the first and twelfth normalized derivatives
were of comparable size, the first-order snapping term would exceed the
twelfth-order term below \(h=(b_*/H_*)^{1/11}\approx0.32\) (in practice
\(M_{i,12}\gg M_{i,1}\) delays this crossover substantially); snapping the
nodes to \(2^{-70}\) to match the 70-bit dyadic arithmetic would remove
this floor at negligible cost, while the experiments keep the \(2^{-40}\)
nodes of the archived code.

\begin{proof}[\normalfont\bfseries Proof of Proposition~\ref{prop:panel-integral}]
For \(z\) distinct from the nodes choose \(c\) so that
\(g-\mathcal{H}g-c\omega^2\) vanishes at \(z\).
There are also double zeros at the \(n\) nodes. Repeated Rolle's theorem
gives a point \(\eta\in(0,1)\) where the \(2n\)-th derivative vanishes.
Since \(\omega^2\) is monic of degree \(2n\), this gives
\(c=g^{(2n)}(\eta)/(2n)!\). At a node the interpolation error is zero
directly. Integrating the pointwise bound and retaining the omitted
derivative weights proves, with \(Ig=\int_0^1 g\) and
\(Qg=\sum_j A_jg(z_j)\),
\[
 |Ig-Qg|\le b_*\,\|g'\|_\infty+
                  H_*\,\|g^{(2n)}/(2n)!\|_\infty .
\]
For two coordinates expand the error as
\((I_1-Q_1)I_2+Q_1(I_2-Q_2)\). In the first term, differentiating under
the integral gives derivative bounds no larger than the corresponding
uniform bounds in direction 1. In the second, \(Q_1\) is a convex
combination of errors on one-dimensional slices in direction 2.
Apply the one-dimensional inequality to each term with \(n=6\) and
multiply by \(h_1h_2\). This proves \eqref{eq:panel-radius}. Adding
the finite-sum interval gives the panel enclosure. The interiors of
the panels are disjoint and their boundaries have zero area, so
addition of interval endpoints proves the global claim.
\end{proof}

\subsection{Derivative bounds over the whole panel}\label{app:jets}
Fix one normalized direction \(\xi_i\) at a time. For a quantity \(V\)
write \(V_k=\partial_{\xi_i}^kV/k!\). A stored nonnegative majorant
\(\bar V_k\) bounds \(|V_k|\) at every point of the panel.
For a sum, add the bounds. For a product \(UV\), Leibniz's formula gives
\((UV)_k=\sum_{j=0}^k U_jV_{k-j}\), so the convolution of majorants
bounds each coefficient. For an affine map \(Z=c_0+\sum_j c_j U_j\),
all positive-order bounds use \(\sum_j|c_j|\bar U_{j,k}\).
The range at order zero is obtained by signed interval propagation of
the bias and all terms. At the input layer this is just the range of a
linear function on the rectangle, which one obtains from the two
endpoints of each input coordinate.

For one activation set \(T=\tanh Z\), \(S=1-T^2\). Monotonicity maps
the preactivation interval to an enclosing interval \([l,u]\) for \(T\).
It gives \(\bar T_0=\max(|l|,|u|)\) and
\(\bar S_0=1-\max(0,l,-u)^2\). Equating the coefficients in
\(\partial_{\xi_i} T=S\partial_{\xi_i} Z\) and in \(S=1-T^2\)
then yields, successively for \(k=1,\ldots,12\),
\begin{equation}
 \bar T_k=\frac1k\sum_{j=1}^k j\,\bar Z_j\bar S_{k-j},\qquad
 \bar S_k=\sum_{j=0}^k\bar T_j\bar T_{k-j}.
 \label{eq:activation-bounds}
\end{equation}
Here and below any outward upper rounding of a majorant is allowed.
The zeroth-order bound for \(S\) retains the small derivative on a panel
where an activation saturates.

For each input \(p\in\{t,y\}\) also propagate the coefficients of
\(\partial_p T=S\partial_p Z\) by convolution. In the first layer
\(\partial_p Z\) is a weight. In the second it is the affine layer's
weighted sum of first-layer derivatives with bias derivative zero.
The readout similarly gives bounds for \(N=N_\theta,N_t,N_y\). This order of
operations covers mixed derivatives such as
\(\partial_{\xi_1}^{12} N_y\). The coordinate \(p\) here denotes the
original network input, while the coefficients always refer to the
normalized panel direction. The starting first directional derivative
of a coordinate varying over a span \(h_i\) is therefore \(h_i\).

Write \(C=B(t)B(y)\). Compute the coefficients of
\[
 W=CN,\quad W_t=B'(t)B(y)N+C N_t,\quad
 W_y=B(t)B'(y)N+C N_y
\]
by the same rules. If a bubble argument \(p\) varies with span \(h\),
its three coefficients through degree two are
\(B(p),h(1-2p),-h^2\), and those of \(B'(p)\) are \(1-2p,-2h\).
Uniform zeroth-order bubble bounds follow from the endpoints and the
stationary point \(1/2\) if present. An argument fixed along the
selected direction has zero positive-order coefficients.

For a polynomial load written as a sum of products of univariate
polynomials in strip-local \(x\) and physical \(y\), apply convolution
to each product. Explicitly, if \(p(s)=\sum_j c_j s^j\) with
\(0\le s\le s_{\max}\) and directional span \(h\), its order-\(k\)
majorant is
\[
  h^k\sum_{j\ge k}|c_j|\binom{j}{k}s_{\max}^{\,j-k}.
\]
This follows by differentiating each monomial and dividing by \(k!\).
The normalized strip-local horizontal coordinate is unchanged by the
affine material map. Inverting \eqref{eq:resistance} gives \(x(t)=Rt\)
on the left strip and \(x(t)=\alpha(1-\kappa)+\kappa R t\) on the
right. Both expressions give \(x=\alpha\) at \(t=\alpha/R\).
For the physical reciprocal load put
\(d_0=1+x(t_0)+y_0\). The physical directional span \(h\) is
\(\lambda h_1\) in direction 1 and \(h_2\) in direction 2. The
denominator on any such slice has form
\(d_*+h\xi_i\) with \(d_*\ge d_0>0\). Its inverse has normalized
derivative \((-h)^k/(d_*+h\xi_i)^{k+1}\), bounded in modulus by
\(h^k/d_0^{k+1}\). The constant load has only its zeroth coefficient.
Finally, convolve the coefficients in \eqref{eq:quad-density}, treating
all factors by magnitude for the derivative bounds. The results at
orders one and twelve are the \(M_{i,k}\) in \eqref{eq:panel-radius}.

\paragraph{Finite-depth networks}\phantomsection\label{app:finite-depth}
The panel rule also encloses the functional of a network with any fixed
finite number of affine and componentwise \(\tanh\) layers and a scalar
affine readout, all with rational coefficients. We verify the two
inputs to Proposition~\ref{prop:panel-integral} for this architecture.

First fix a material panel, a reference direction \(\xi_i\), and a
network coordinate \(p\in\{t,y\}\). For each output \(X\) of a layer
carry its signed range and bounds on the normalized coefficients of
both \(X\) and \(\partial_p X\) through order twelve. At the input
layer the order-one coefficient of the coordinate in direction \(i\)
is \(h_i\); all other positive-order coefficients vanish. The two
coordinate derivatives start at the corresponding entries of the
identity matrix. For a unit with
\(Z=b+\sum_j c_j X_j\) and \(T=\tanh Z\), suppose all these bounds
hold for its inputs. The affine range encloses \(Z\); monotonicity
then gives the signed range of \(T\). Equation~\eqref{eq:activation-bounds}
gives the majorants of \(T\) and \(S=1-T^2\) successively through
order twelve, since its only divisions are by positive integers.
The bias has zero derivative, so
\[
 (\partial_p T)_k
   =\sum_{r=0}^k S_r \sum_j c_j(\partial_p X_j)_{k-r}.
\]
Taking absolute values and rounding each majorant up proves the
induction step for both gradient components, including
\(\partial_{\xi_i}^{12}\partial_p T\). The affine readout and the
bubble products above give the coefficients of \(W,W_t,W_y\).
On each strip the inverse map has constant derivative \(\lambda>0\),
and the reciprocal load has denominator \(1+x(t)+y\ge1\). The load
bounds above and convolution in \eqref{eq:quad-density} therefore give
\(M_{i,1}\) and \(M_{i,12}\) throughout that strip's panel.

At each rational quadrature node the general-depth implementation
propagates signed intervals for the values and both first derivatives.
If \(I_T\) encloses \(T\), use
\(I_S=[0,1]\cap(1-I_T^2)\), taking the interval square as in
Appendix~\ref{app:rounding}. Then
\(I_S\sum_j c_j I_{\partial_p X_j}\) encloses \(\partial_p T\).
Outward dyadic conversion, affine sums, products and the certified
\(\tanh\) endpoint evaluations of Appendix~\ref{app:rounding}
preserve inclusion at every layer. The readout, bubble factors,
positive material Jacobian and exact rational load at the node thus
give an interval for the signed density. Outward weighted summation
gives \(Q_K^-,Q_K^+\); adding the radius \eqref{eq:panel-radius}
completes the enclosure. This argument proves validity for each
completed mesh. The widths and work may depend on every layer's
weights, and a fixed budget can leave a target unresolved.

\subsection{Enclosing all arithmetic at a quadrature node}\label{app:rounding}
Both node implementations use directed dyadic arithmetic and validated
activation values. The two-layer implementation also bounds the error
in computing \(W,W_t,W_y\) by a shared fixed-point forward pass.
Fix an integer precision \(p\) and write \(\Lambda=2^p\). The measured
Hermite runs use \(p=70\). An interval with integer endpoints
\([l,u]\) represents \([l/\Lambda,u/\Lambda]\). A rational \(r\) is enclosed
by \([\lfloor \Lambda r\rfloor,\lceil \Lambda r\rceil]\).
For interval multiplication take the minimum and maximum of the four
integer endpoint products, divide by \(\Lambda\), and round down and up,
respectively. For a square, use zero as the minimum if the interval
contains zero. Integer interval sums are exact. These rules also give
outward upper rounding in \eqref{eq:activation-bounds}.

For a fixed-point center \(\tilde v\) (in real units), store bounds
\(|v|\le a/\Lambda\) and \(|v-\tilde v|\le e/\Lambda\) for its exact counterpart.
Weights and input coordinates are rounded down, so the initial error is
at most one grid unit. Addition adds both bounds componentwise.
If a second quantity has bounds \((c,q)\), multiplication followed
by fixed-point truncation admits bounds
\begin{equation}
 \left(\left\lceil ac/\Lambda\right\rceil,\;
 1+\left\lceil(aq+ce+eq)/\Lambda\right\rceil\right).
 \label{eq:node-roundoff}
\end{equation}
Indeed, expansion of the product of the perturbed factors gives
the two linear error terms and their product. Rounding the resulting
center incurs at most one further grid unit.

For a dyadic preactivation center \(z\), enclose \(e^{-2|z|}\) and map
it through the decreasing function \(r\mapsto(1-r)/(1+r)\).
Oddness handles a negative argument. To enclose the exponential the point
routine decomposes the integer \(\Lambda|z|\) into base-256 digits. Each
digit contributes an exponential of a nonpositive rational argument.
The code brackets this argument by directed decimal division and
evaluates the exponential at both endpoints. The software assumption
here is the arithmetic specified for Python's \texttt{decimal} module,
implemented by \texttt{libmpdec} in the CPython C extension. It
specifies correct rounding to nearest, ties to even, for the exponential
and gives the adjacent representable numbers via \texttt{next\_minus}
and \texttt{next\_plus}~\cite{pythondecimal}. Taking one such step
outwards covers even an exponential error strictly below one ulp,
measured by the spacing from the returned value toward the exact
value. This directional spacing also covers a decimal power of ten,
where the two adjacent spacings differ. Intersecting with \([0,1]\),
rounding out to the dyadic grid and multiplying the nonnegative factor
intervals encloses the exact exponential. For \(2|z|\ge p+2\),
\(1-\tanh |z|\le2e^{-2|z|}\le 2e^{-p-2}<2^{-p}\), giving the direct
enclosure \([1-1/\Lambda,1]\). The finite-depth interval evaluator takes
the lower and upper point bounds at the endpoints of a preactivation
interval. The two-layer center evaluator takes the lower point bound
as center and requires width at most
\(64/\Lambda\). A wider first enclosure triggers evaluation of the single
exponential of the full argument with the same bracketing principle.
If the check still fails the routine signals an error. Since
\(|\tanh'|\le1\), an input center error \(e/\Lambda\) then gives output
center error at most \((e+64)/\Lambda\). For \(1-\tanh^2 z\) use the
square error from \eqref{eq:node-roundoff} and the exact modulus bound
one. For a preactivation interval the monotonic endpoint evaluations
bound its whole image.

Applying these bounds through the actual order of affine sums, products,
activations and the three bubble formulas in Appendix~\ref{app:jets}
gives one center error for each of \(W,W_t,W_y\), uniform over all
node locations. Here \(0\le B\le1/4\) and \(|B'|\le1\). The error in
the center of \(1-2p_0\), for an input \(p_0\in[0,1]\), is at most
twice that of \(p_0\). The density calculation expands the three
centers by their respective errors, squares each derivative interval,
and encloses the signed sum \eqref{eq:quad-density} by directed
interval arithmetic. The reciprocal load is an exact rational at a
rational node. For a polynomial load the strip-local polynomial factors
are evaluated there with rational arithmetic before outward enclosure
and summation. Finally the code encloses \(h_1A_j,h_2A_k\) outwards,
multiplies by the node intervals and sums. Thus its panel endpoints
enclose exactly the finite sum in Proposition~\ref{prop:panel-integral}.

\subsection{Convergence to a prescribed integration width}
\label{app:quad-limit}
Fix a network, its two strips, and a single fixed load (or a fixed load
projection degree). Write \(h=\max(h_1,h_2)\). In exact arithmetic the
positive-order majorants of order \(k\) in Appendix~\ref{app:jets} are
\(O(h^k)\), uniformly in the panel location. To see this, coordinate
increments have a single first coefficient \(O(h)\), polynomial and
reciprocal coefficients have the displayed bounds, and the zeroth
coefficients of every network value and gradient are bounded on each
closed strip. In each convolution the factors of orders \(j\) and
\(k-j\) contribute \(h^j h^{k-j}\). The activation recurrence uses the
same total order and only smaller derivative orders before the final
square convolution. Induction on the layer and derivative order
therefore gives the claim. Constants may depend on the weights, the
load and the conductivity. Since the summed panel area is one,
the total exact-arithmetic truncation bound is \(O(b_*h+H_*h^{12})\).
The first term accounts for the snapped nodes even when it is numerically
much smaller than the second.

There are finitely many operations per panel at fixed network size, load
degree and rule order. Operands in the bound recurrences are uniformly
bounded. Each directed dyadic upper rounding adds at most \(2^{-p}\).
Using bounded products and induction again gives order-\(k\) upper
bounds \(O(h^k+2^{-p})\) for \(k\ge1\). Boundedness of the zeroth-order
activation ranges suffices for this induction. Equation~\eqref{eq:node-roundoff}
and the checked activation error give node widths \(O(2^{-p})\) for
the two-layer implementation. For the finite-depth interval evaluator,
outside saturation the integer \(2^p|z|<2^p(p+2)/2\) has \(O(p)\)
base-256 digits. Each exponential factor lies in \([0,1]\).
The decimal estimate below applies to its argument, of modulus at most
\(p+2\), so its width after dyadic conversion is \(O(2^{-p})\).
Multiplying two intervals in \([0,1]\) adds at most their widths
and two units of dyadic rounding. The full digit product thus has
width \(O(p\,2^{-p})\), as does the point enclosure after the
2-Lipschitz map \(r\mapsto(1-r)/(1+r)\). Monotonicity and the
1-Lipschitz bound on \(\tanh\) add at most the input interval width.
Induction through the fixed network gives node widths \(O(p\,2^{-p})\).
Their contribution has this same order after weighting, since the
positive exact node weights sum to one over the mesh. For \(m\) panels,
rounding the panel radii, weights and weighted sums adds at most
\(O(m\,2^{-p})\) at either depth. Consequently joint
refinement with \(h\to0\) and \(m\,2^{-p}\to0\) makes the total width
vanish. For example, uniformly bisect both coordinates at level \(j\)
on each strip, giving \(m=2\cdot4^j\), and increase the number of
fractional bits faster than \(2j\) by an unbounded margin. At a fixed
mesh arbitrary precision also reduces point-enclosure error.

To verify the activation width check, consider the direct fallback
outside saturation, where \(0\le 2|z|<p+2\). Write
\(p_{10}=\lfloor p/3\rfloor+12\) for its decimal precision and
\(u_{10}=10^{1-p_{10}}\). Directed division brackets the argument in an
interval of width at most \((p+2)u_{10}\). On the nonpositive half-line
the exponential is 1-Lipschitz and has values in \([0,1]\), so
rounding and expanding its two endpoints by one decimal neighbor adds
at most \(4u_{10}\) to this width. Thus the exponential interval has
width at most \((p+6)u_{10}=o(2^{-p})\), since \(10^{1/3}>2\).
The map \(r\mapsto(1-r)/(1+r)\) has derivative of modulus
\(2/(1+r)^2\le2\) for \(r\ge0\). Outward dyadic conversion adds at
most \(2/\Lambda\) across the endpoints, giving width at most
\(2/\Lambda+2(p+6)u_{10}=2/\Lambda+o(2^{-p})\).
In fact \(2^p(p+6)u_{10}\le 10^{-10}(p+6)(2/10^{1/3})^p<1\)
for \(p\ge64\), since the upper bound is decreasing there and is
below one at \(p=64\). The fallback therefore passes the \(64/\Lambda\)
check at every precision in the continuation. This
unrestricted arithmetic argument supplies a convergent path for each
fixed outer stage of the sharpness result in Theorem~\ref{thm:sharpness}.

\subsection{The public interval-subdivision comparator}\label{app:mpfr}
The comparator adapts the smooth PDE kernel of Gr\"undler, Maibaum and
Petersen~\cite{grundler}. Each box uses physical coordinates. Its
horizontal interval lies in one material and hence has an exact affine
image in the network coordinate. The code encloses both endpoints using
128-bit MPFR directed rounding~\cite{mpfr}.

Consider the product of a rational coefficient \(c\), enclosed by
\([c_-,c_+]\), and an input in \([v_-,v_+]\). To bound it below, select
the smaller input when \(c\ge0\) and the larger input otherwise. For
this selected value \(v_*\), the product \(cv_*\) is at least
\(\min(c_-v_*,c_+v_*)\). For the upper bound select the other input
and maximize over the coefficient endpoints. These choices use the
exact sign of the rational coefficient. Directed fused multiply-add
then accumulates the lower and upper sums from the bias interval.
Monotonicity of \(\tanh\) encloses the activation. The directed
interval for its derivative and the chain rule propagate both first
derivative components through the two layers.

Enclose \(B(t),B(y)\) using their endpoint values and their interior
maximum \(1/4\) whenever the interval contains \(1/2\). The interval
for \(B'\) follows from its linear expression. Combine these bounds
with \(v_x=W_t/\lambda,\ v_y=W_y\) and the physical source. For a
physical box \([x_l,x_h]\times[y_l,y_h]\) the reciprocal-source range is
\([1/(1+x_h+y_h),1/(1+x_l+y_l)]\). Directed operations then give
a signed density range \([l,u]\) valid at every point. Multiplication
by exact physical area \(A\) encloses the integral in \([Al,Au]\).
The comparator subdivides the leaf of largest integral width into four,
intersects each new density range with the parent range, and replaces
the parent integral with the exact sum of the child contributions. If
the new ranges are \([l_i,u_i]\) and the areas \(A_i\), then
\[
 Al\le\sum_i A_i l_i\le\sum_i A_i u_i\le Au
\]
because \(A_i>0,\ \sum_iA_i=A\) and the new ranges are nested in
\([l,u]\). This proof allows negative density values. All area products
and global sums use exact rationals. After \(k\) four-way splits from two
roots the public method has evaluated \(2+4k\) boxes and retains
\(2+3k\) leaves, with no point evaluations. After \(k\) binary splits
the Hermite method has evaluated \(2+2k\) remainder boxes and retains
\(2+k\) leaves. Each newly measured Hermite panel costs 36 point
evaluations, including panels subsequently discarded.

\section{Experimental protocols and independent checks}\label{app:experiments}

\subsection{Training, decisions and paired reductions}

For the 24 fields on the original twelve problems we used the discrete
Ritz objective on material-aligned grids.
A greedy fit with four shallow hidden units and the unit source supplied
the initializer for each coordinate representation. The two-layer fit
then used the actual load, two sweeps of coordinate search over the
hidden parameters and minimization of the discrete quadratic energy over
the affine readout.
The search used a tensor Simpson grid with 12 intervals in $x$ per
material and 24 in $y$. The final readout fit used 32 and 64 intervals,
respectively. Changing to $s(x)$ changed the evaluated horizontal
coordinate and its derivative while preserving the physical quadrature
weights. The input coefficients for verification were the rational
numbers stored after training. No reference temperatures entered training
or selected a weight file. The archived protocol specified
the inputs, training procedure, stopping rules, timing order and fallback
before each test network was trained. Training was specific to each PDE.

The online neural verifier used six quadrature nodes per axis, 70-bit
dyadic arithmetic, a 2,048-panel ceiling, witness degree at most ten per
material and at most 40 refinement stages. The reciprocal-source
projection started at degree six with an allowed maximum of twelve.
All 24 final certificates used a degree-six or exact source and
396--3,600 quadrature points apiece. The largest reciprocal-load
correction was below $0.000344$ in energy-norm units.

Table~\ref{tab:percase} lists the intervals returned before any use of a
reference solution. The final column is a retrospective comparison on each
fixed pair. Write $E_x,E_s$ for their true errors, $D_x,U_x,D_s,U_s$ for
their certified endpoints, and $L_x,H_x,L_s,H_s$ for the corresponding
lower and upper bounds on $F_f$. The latter are the first-round Hermite
endpoints at width $10^{-4}$ from Section~\ref{sec:matched-widths}.
They use the physical load on both fields. Expanding the squared error
and using the weak equation gives $E_x^2-E_s^2=F_f(v_x)-F_f(v_s)$, so
\[
 \max\{D_x^2-U_s^2,L_x-H_s\}\ \le\ E_x^2-E_s^2\
 \le\ \min\{U_x^2-D_s^2,H_x-L_s\}.
\]
Both subtractions use exact rational input endpoints. Eleven of the twelve
values of $L_x-H_s$ are positive. In the remaining row
($\alpha=1/3,\kappa=8$, reciprocal source), $D_x^2-U_s^2>0$.
There is consequently a strict improvement even for the four pairs in
which both models exceed the absolute tolerance.

\begin{resulttable}
\caption{Physical ($x$) and resistance ($s$) error intervals, rounded
outward to five decimal places. Here $r=(1+x+y)^{-1}$.
The final column bounds $10^6(E_x^2-E_s^2)$ from below, rounded down to
two decimal places. Decisions used the original rational squared endpoints.}
\label{tab:percase}
\setlength{\tabcolsep}{4pt}
\begin{tabular}{rrcllr}
\toprule
$\alpha$ & $\kappa$ & $f$ & $[D_x,U_x]$ & $[D_s,U_s]$ & Lower bound\\
\midrule
$1/3$ & $1/40$ & $1$ & $[0.29690,0.45150]$ & $[0.04452,0.15361]$ & 95771.74 \\
$1/3$ & $1/40$ & $r$ & $[0.14265,0.22630]$ & $[0.03180,0.08301]$ & 23079.65 \\
$1/3$ & $8$ & $1$ & $[0.01405,0.01464]$ & $[0.00532,0.00885]$ & 119.32 \\
$1/3$ & $8$ & $r$ & $[0.00867,0.01163]$ & $[0.00530,0.00737]$ & 21.00 \\
$1/3$ & $40$ & $1$ & $[0.01512,0.03196]$ & $[0.00809,0.01120]$ & 350.01 \\
$1/3$ & $40$ & $r$ & $[0.01385,0.01439]$ & $[0.00551,0.00666]$ & 147.57 \\
$7/16$ & $1/40$ & $1$ & $[0.19580,0.34116]$ & $[0.04713,0.13869]$ & 44769.72 \\
$7/16$ & $1/40$ & $r$ & $[0.08912,0.16692]$ & $[0.03091,0.07257]$ & 9896.11 \\
$7/16$ & $8$ & $1$ & $[0.01808,0.01930]$ & $[0.00713,0.01119]$ & 202.04 \\
$7/16$ & $8$ & $r$ & $[0.00853,0.01284]$ & $[0.00493,0.00941]$ & 5.96 \\
$7/16$ & $40$ & $1$ & $[0.02181,0.04007]$ & $[0.00762,0.01041]$ & 537.90 \\
$7/16$ & $40$ & $r$ & $[0.01606,0.01957]$ & $[0.00524,0.00607]$ & 221.34 \\
\bottomrule
\end{tabular}
\end{resulttable}

The decisions also depend on the requested accuracy and ratio.
We reapplied \eqref{eq:decide} to the same 24 rational endpoint pairs.
At ratio two, lowering the tolerance from 0.015 to 0.010 gave five
certifications, fourteen above tolerance and five undecided. Raising the
tolerance to 0.020 gave fourteen, nine and one. At tolerance 0.015,
reducing the ratio from two to 1.5 gave eight, twelve and four.
These counts use the original enclosures without further refinement.

\subsection{Two definitions of the delivery workload}

For the twelve independent cold requests each algorithm began from empty
state. The order of cases and of the three routes (the adaptive verifier,
an earlier non-adaptive prototype verifier retained in the archived
harness with fixed degree-six witnesses and $10^{-6}$ integral width at
80 bits, and the direct two-patch $p$-adaptive FE solve) was rotated over
three serial rounds. The first cost column in Table~\ref{tab:delivery}
includes reading the field, strict verification and any replacement. The
training-inclusive column adds the actual training and serialization time
for that trial. The direct reference in this comparison is a conforming,
material-aligned two-patch $p$-adaptive finite element solve with a
certified error bound. The direct
and fallback solver both use witness degrees up to twelve and a
50-bit coefficient budget. For each accepted network the direct solver
also received a separate cold request at the unrounded achieved $U^2$.

The second prespecified delivery workload allowed each route its own cache.
The first twelve requests used resistance coordinates on distinct PDEs.
The next twelve paired the same PDEs with separately trained physical
networks. On the first twelve requests the medians were 19.17 s for the
network-and-fallback route and 4.55 s for direct finite elements. On
repeated PDEs a previously certified field could be returned if the task
was delivery. A request to certify a new frozen predictor still required
examining that predictor. The prospective cost criterion required every
requested field to be delivered and the proposed route to win all three
paired rounds.

\subsection{Assessment and ranking of the frozen pools}\label{app:pool-protocols}

For each of P1--P4 and each coordinate, eight width-four runs with
different seeds supplied terminal predictors. The seed-zero trajectory
also supplied eight Adam checkpoints, at steps 1, 4, 16, 64, 256, 1,024,
4,096 and 16,384, all before L-BFGS. Four further runs used widths 4, 6,
8 and 12 with a common new seed. Four perturbations of the seed-zero
terminal fit used two Gaussian directions at relative amplitudes 0.001
and 0.01. Training used the same binary64 Ritz quadrature and optimizer
schedule as in Section~\ref{sec:scaling}. The fixed order of candidates
was identical across routes. Route order rotated by problem and round.
Both pool studies (Sections~\ref{sec:assessment} and~\ref{sec:ranking})
ran serially under Windows 11 with CPython 3.14.7.

For the shared and cold control routes, the projected-load degree was
zero for the constant source and eight for the reciprocal source. Both
the base witness gap and the full network integration width were
requested at $\varepsilon^2/32$. The witness degree was capped at ten.
A shared refinement requested a gap sixteen times smaller with degree
capped at twelve. It retained the load and network interval and
intersected the two physical squared-error intervals. The FE distance
route used the actual certified radius of its reference field, including
the load correction, as in Appendix~\ref{app:distance}. The fixed-width
integrals used six nodes per axis, 70 fractional bits and at most 2,048
active panels.

For the subsequent matched-distance comparison we checked the base and
enriched polynomial coefficients against the archived shared witnesses.
Their physical radii ranged from \(0.150\varepsilon\) to
\(0.174\varepsilon\) at base precision and from \(0.023\varepsilon\)
to \(0.043\varepsilon\) after enrichment (rounded). We intersected
the two distance enclosures whenever the first was undecided. In the
adaptive comparison a fresh cache on each problem retained the geometry,
witnesses by load degree and the quadrature rule. Each new network
started its own integration. The six routes' squared-error enclosures
and the Fourier-functional check below had a common intersection for
each of the 192 networks.
Section~\ref{sec:assessment} timings come from one unified three-round
rotated serial run of all six strict routes plus Gauss (84 cold-process
units) on the same Windows~11, CPython~3.14.7, i5-12500H host, pinned
to performance cores (mask~\texttt{0xff}, above-normal priority,
process/thread EcoQoS disabled), with archived-receipt endpoint checks
run after stopping the clock. After a brief battery excursion during the
last three round-three P4 units, the entire seven-route round-three P4
block was replayed continuously on AC power (battery saver off). The
preserved earlier unpinned four-route archive gave median totals of
255.76, 278.18, 313.07, 315.91 and 3.51~s, and the separate single
paired adaptive pass gave 257.53 versus 251.04~s (fresh versus cached).

As a post-decision check, we enclosed the physical solution energy by
an independent Fourier calculation and added the physical functional
interval from the ranking run. Using the actual base-witness squared
interval width for each field, the resulting error enclosure lay wholly
in the sufficient acceptance band on 16 fields and in the sufficient
rejection band on 124. The check did not place the remaining 52 in
either band. Table~\ref{tab:full-assessment} reports the decisions
obtained from the endpoints themselves.

Ranking used one physical integral sweep per candidate, retaining its
last complete enclosure even when a target was missed. For the independent
floating check we used composite eight-point Gauss quadrature on four
and then eight uniform panels per axis on each material. Write $g_i$ for
the fine estimate and $\delta_i$ for its absolute change from the coarse
one. The diagnostic assigned a sign to $g_i-g_j$ only when its magnitude
exceeded $4(\delta_i+\delta_j)+64\epsilon_{\rm mach}
\max(1,|g_i|,|g_j|)$, where $\epsilon_{\rm mach}=2^{-52}$.
This margin uses the measured change between grids. Four of its 35
opposite signs involved the P3 physical seed-five predictor and the other
31 involved the P4 physical seed-three predictor. A separate run of the
same validated integrator reproduced the rational endpoints on the recorded
meshes.

We checked all 37 weights in the disputed pairs with a separate
implementation of the network, its gradient and the physical load.
At 16 uniform panels per axis the four P3 signs agreed with the strict
order. The eight-panel rule had overestimated \(F_f\) of the seed-five
field (27.014 versus 6.442 with the split rule below) and underestimated
all four comparators (2.518--5.659 versus 50.067--51.201).
On P4 the 31 signs remained reversed at 128 panels per axis. At
\(y=1/2\) the peak of \(a|\nabla v|^2\) lies near \(x=0.47520915\);
its full width at half height is about \(7.3\times10^{-7}\).
The nearest abscissa of the eight-panel rule is about \(0.00390\) away.

For the five P3 fields and the P4 seed-three field we subdivided each
horizontal quadrature line near the first- and second-layer transitions.
Gauss orders 8, 10 and 12, with 16, 32 and 64 vertical panels
respectively, each gave values inside all six archived intervals.
For P4 the finest split rule gave \(F_f=15030.157375\) to the digits
shown. The uniform 128-panel rule gave \(-0.145247\). With the finest
split rule for these six fields and the uniform rule for the remaining
31, all 37 estimates lay in the strict intervals and all 35 signs
agreed. These floating checks use no rigorous remainder bound.

We also bounded the gradient energy of these physical-coordinate fields on
a small rectangle using only
temperature values. Take \(x_0<x_1\) in the right material and let
\(m_I\ge0\) bound \(\lvert v(x_1,y)-v(x_0,y)\rvert\) from below for
\(y\) in a subinterval \(I\). Cauchy--Schwarz on each horizontal
segment and \(|f|\le1\) give, for disjoint \(I\),
\[
 F_f(v)\ \ge\
 \frac{\kappa}{x_1-x_0}\sum_I |I|m_I^2
 -\frac{|b_3|+\|w_3\|_1}{18}.
\]
The last term uses \(\int_\Omega B(x)B(y)\,dx\,dy=1/36\) and
\(|\tanh|\le1\). A separate rational interval calculation enclosed
the two traces using an alternating series for the exponential.
On P4 we used \(x_0=0.4752082,\ x_1=0.4752101\) and divided
\([0.48,0.52]\) into 16 equal parts. It gave \(F_f\ge673.41\)
for seed three. On P3, taking \(x_0=0.361,\ x_1=0.367\) and 80
parts of \([0.30,0.70]\) gave \(F_f\ge11.30\) for each of the four
comparators. The original Hermite upper bound on P3 seed five was
below \(6.443\), and all 31 opposing upper bounds on P4 were below
zero. These 35 comparisons replace the
lower endpoint on the higher-energy side without integrating its
gradient.

\subsection{Scale study by problem and derivative diagnostics}\label{app:scale-diagnostics}

The 456 online runs used Linux x86-64, CPython 3.13.18 and NumPy 2.4.6.
The Colab CPU session reported one physical core and two available
logical CPUs, with the BLAS and OpenMP thread limits set to one.
Each width run traversed three targets with six nodes per axis and
70 fractional bits. Each independent absolute run could refine the
integral, the witness or the load projection, choosing the largest
contribution to the squared-interval width among those it could improve.
The nominal limits applied separately to the two runs. A complete
initial mesh and operations already in progress could overrun the
clock. The longest measured internal time was 120.93 s. Time was the
final budget limit on every unsuccessful run. The integrator times
summed to 8,925.29 s for width and 9,047.50 s for absolute error. The
outer process times summed to 5.05 h, including startup. Training,
subsequent fixed-mesh replay and the per-field diagnostics are outside
both totals.

For the 24 weight files shared with the assessment pool, the squared-error
intervals from the adaptive and scale-study absolute runs intersected in
every case. The decisions agreed for 23 fields. For the physical-coordinate
P4 field with seed two, the adaptive route was undecided and the scale-study
run proved that the error exceeded tolerance.

\begin{resulttable}
\caption{Results by physical problem at the scale-study budget. Each
problem had 57 predictors. Columns 2--4 count width runs reaching each
target; the last four decompose the absolute-error run as in
Table~\ref{tab:full-scaling}.}\label{tab:scale-problems}
\footnotesize
\setlength{\tabcolsep}{0pt}
\begin{tabular*}{\linewidth}{@{}l@{\extracolsep{\fill}}rrrrrrr@{}}\toprule
PDE & $1/64$ & $10^{-3}$ & $10^{-4}$ & $U\le\varepsilon$ & \& $U\le2D$ & $D>\varepsilon$ & Strad.\\ \midrule
P1 & 53 & 51 & 46 & 38 & 36 & 10 & 9\\
P2 & 54 & 53 & 49 & 36 & 34 & 13 & 8\\
P3 & 53 & 47 & 47 & 35 & 33 & 11 & 11\\
P4 & 41 & 37 & 35 &  6 &  6 & 34 & 17\\
\bottomrule\end{tabular*}
\end{resulttable}

Table~\ref{tab:scale-problems} gives the outcomes on each problem.
The unit costs in Figure~\ref{fig:scaling-relations} use four interior
rectangles per field. We divided the time for four panel sums by their
144 nodes and the time for four directional remainder evaluations by
four. The plotted values are the medians for each architecture. At
depth two, increasing the width from 4 to 64 raised the median time per
remainder box from 6.61 to 90.26 ms. The node cost was not monotone
over the smaller widths; deeper networks used the signed-interval node
evaluator and had higher median node times (Section~\ref{sec:scaling}).

For the panel-count fit, let $\sigma=\max_i\|(W_1)_{i,:}\|_2$. We fixed
problem, coordinate, depth, seed and penalty and varied width. We fitted
$\log(\text{active panels})$ against $\log\sigma$ when at least three
widths reached $10^{-4}$. Of 60 groups, 36 admitted a fit, all at depth
two. The other depths had only two widths each. The median slope was
0.144 and the range was $[-1.207,2.222]$. Width varies with $\sigma$ in
these fits, and a time-limited mesh supplies only a censored observation.
At the tightest target, 56 of the 60 unpenalized resistance integrals
and 59 of their penalized partners reached the requested width. Only
the 56 joint successes enter the cost ratios in Section~\ref{sec:scaling}.

On each initial material panel and in each coordinate direction we also
divided the rigorous twelfth-derivative coefficient bound by the largest
absolute signed Taylor coefficient on a $17\times17$ floating-point
grid. For width 32 the median material--direction ratios were
$4.81\times10^8$, $2.48\times10^{15}$ and $2.35\times10^{20}$ at
depths two, three and four. The denominator samples the derivative on a
finite grid, so the quotient gives a diagnostic of bound looseness. A
separate floating Gauss estimate used one panel per material and 16 nodes
per axis. Of the 228 estimates, 175 lay inside the last complete rigorous
functional interval, 53 below it and none above it. The median time was
5.74 ms, taking the median of three evaluations per field before the
median over fields. This check measured the integral alone.

\subsection{Inputs, counters and budget limits in the integration study}\label{app:budget-study}

The two stress parents were $(\alpha,\kappa,f)=(1/3,8,1)$ with coordinate
$s$ and $(7/16,40,r)$ with coordinate $x$. Widening grew each layer from
four to eight active units, yielding 105 parameters. The original features
and output weights were retained. Four new first-layer features feed four
new second-layer units that also mix in original features and have nonzero
output weights. Steepening multiplied all first-layer weights and biases by
eight. The combined construction applied widening first. All six variants
were frozen deterministic perturbations.

The primary study used 30 pairs (60 fresh workers). Two extra rounds on
both parents and both combined perturbations contributed 16 additional
workers for timing checks. The four targets were traversed in decreasing
order within a worker, giving 304 checkpoint records in total. Cases were
timed serially with alternating method order. The integration clock begins
at adapter entry and includes input decoding, initialization and, for the
public C++ program, native process startup and communication. The cold
clock additionally includes the Python worker startup and imports.
The clock limit permits completion of an atomic operation already in
progress. If the clock expires while a refined mesh still lacks a complete
quadrature sum, Hermite returns its last complete enclosure and charges
the partial work. The two combined perturbations consumed 44,856 and
48,132 point evaluations at the end of their primary sweeps, respectively.
The comparison used an Intel Core i5-12500H under Windows 11, Python
3.14.7 and GCC 16.2.0. The public kernel used 128-bit MPFR with outward
rounding. The higher-ceiling counts in Table~\ref{tab:raised-budget}
combine two later batches. The first retains the eight original sweeps on
four inputs. For the remaining 22 trained fields and four perturbations,
the extended-batch protocol fixed the weight hashes, four targets, alternating
method order and both budgets before timing. The second batch used the
same machine, interpreter and native binary. Each input contributes one
sweep per method at the higher ceiling.

We first built the unmodified public program and reproduced exact rational
endpoints and evaluation counts at all 24 tested checkpoints of its Poisson
and convection--diffusion--reaction examples, using both uniform and
maximum-gap refinement. Our adapter preserves the maximum-gap priority,
four-child subdivisions, inherited parent bounds and exact area-weighted
summation. The two root rectangles cover the physical materials. A
Hermite refinement bisects one axis. A public box evaluation
encloses the density throughout a rectangle and uses zero sampled points.
A Hermite box evaluation computes directional remainder bounds. Every
reported width threshold has the same meaning for both methods regardless
of these differences in work units.

At \(1/8\) the 17 jointly successful trained cases used median times of
0.049 s for public subdivision and 0.179 s for Hermite. The respective
median counts were 30 interval boxes and 32 remainder boxes plus 684
points. At \(1/64\) the 13 jointly successful cases used 378 interval
boxes and 38 remainder boxes plus 900 points, respectively. The
median Hermite runtime at \(10^{-4}\) over all 24 trained inputs
was 0.337 s.

To isolate the effect of the leaf ceiling, we kept the 15 s limit and
raised the common ceiling to 131,072. The first post hoc study used the
two trained parents and their combined perturbations. A separate set of
serial sweeps covered the 26 remaining inputs under the same limits.
Table~\ref{tab:raised-budget} retains the original four measurements and
reports each weight once in the pooled counts. The higher ceiling allowed
the public method to reach $10^{-3}$ on nine weights. At $10^{-4}$ all
30 public sweeps and the two unsuccessful Hermite sweeps used their time
allowance.

\begin{resulttable}
\caption{Sensitivity to the leaf ceiling at 15 s and 131,072 active leaves.
The upper panel counts inputs reaching each target width. The lower panels give
the reasons for misses at $10^{-4}$ (left) and the last certified widths on the
two combined perturbations (right, rounded to six decimals).}
\label{tab:raised-budget}
\begin{tabular*}{0.91\linewidth}{@{\extracolsep{\fill}}lrrrrrr@{}}
\toprule
&\multicolumn{2}{c}{Original four}&\multicolumn{2}{c}{Additional 26}
&\multicolumn{2}{c}{All 30}\\
\cmidrule(lr){2-3}\cmidrule(lr){4-5}\cmidrule(lr){6-7}
Target width & Public & Hermite & Public & Hermite & Public & Hermite\\
\midrule
\raisedBudgetRows
\bottomrule
\end{tabular*}
\par\vspace{0.6em}
\begin{tabular*}{0.435\linewidth}[t]{@{\extracolsep{\fill}}lrr@{}}
\toprule
Misses at $10^{-4}$ & Public & Hermite\\
\midrule
\raisedEndRows
\bottomrule
\end{tabular*}%
\hspace{0.04\linewidth}%
\begin{tabular*}{0.435\linewidth}[t]{@{\extracolsep{\fill}}lrr@{}}
\toprule
Combined perturbation & Public & Hermite\\
\midrule
\raisedStressRows
\bottomrule
\end{tabular*}
\end{resulttable}

The public algorithm intersects each child's density range with its
parent's. Since the four child areas sum to the parent area, replacing
the parent's contribution gives a nested global enclosure after every
completed split. Hermite can skip node evaluation while twice its total
remainder radius exceeds the next target. This saves point evaluations,
but when the timer expires it can return only the last fully evaluated
mesh. In both combined perturbations this was still the $1/64$ mesh.
At the raised ceiling the public method returned the narrower interval
on the constant-load perturbation. Hermite returned the narrower one on
the reciprocal-load perturbation.

In a separate post hoc comparison we selected the two smooth trained parents
for sweeps through $10^{-3}$, allowing 60 s and 524,288 active rectangles per method.
Both methods attained all three targets on each parent. The public method
was faster at $1/8$ on both. For these two parents alone, the public-to-Hermite
checkpoint-time ratios at $10^{-3}$ were \parentRatios{}, respectively
(Table~\ref{tab:tight-pairs}). Including interpreter startup and
imports gave cold-time ratios of \parentColdRatios{}.

\begin{resulttable}[H]
\caption{Two selected trained parents at $10^{-3}$, with 60 s and
524,288 leaves per sweep. Time through the target includes the coarser
checkpoints. Cold time includes the whole fresh worker process.}
\label{tab:tight-pairs}
\begin{tabular}{llrrrr}
\toprule
Parent & Method & Boxes & Points & Through target (s) & Cold (s)\\
\midrule
\tightBudgetRows
\bottomrule
\end{tabular}
\end{resulttable}

The programs differ in language, arithmetic precision and subdivision
scheme; high-order external validated integrators (such as complex-ball
Gauss--Legendre or Petras's self-validating rules \cite{petras}) were not
benchmarked here. The ratios measure their joint effect on these two
weights and this machine.

\subsection{Controls and reproducibility}\label{app:controls}

\noindent\textbf{Checks against analytic or independently enclosed quantities.}
An analytic control for the decision rule used $\alpha=2/5,\kappa=3$,
$u=B(s)B(y)$ and $v=(1+\lambda)u$, with the source obtained by
differentiating $u$ on each patch. At $y=1/2$ the common trace of $a u_x$
is $-5/36$. Integrating the squared polynomial gradients directly gives
$E^2=(221/6075)\lambda^2$. At $\lambda=393/5000$ the verifier certified
$U\le0.014991515745$. At $\lambda=787/10000$ it proved
$D\ge0.015010588680$. The exact case $\lambda=0$ had $D=0$ and a positive
computed $U$, so the ratio rule correctly left it unresolved.
For the twelve test PDEs, a post-decision Fourier calculation independently
enclosed the projected solution energy. Combining it with the original
network integration interval checks the PDE witnesses; both error
intervals share the same network contribution.

Both integration adapters were also checked with a constant network readout
$N=1$. For the homogeneous constant-load case the identities
$\int_0^1B=1/6$, $\int_0^1B^2=1/30$ and $\int_0^1(B')^2=1/3$ give
$F_f=2/(3\cdot30)-2/36=-1/30$. Further controls compared the endpoints
to exact polynomial moments for two materials and to rigorous moment
enclosures of the reciprocal-source integral.

\noindent\textbf{Numerical diagnostics.}
For a mesh-refinement
check on the six stress inputs, an independent physical-coordinate evaluator integrated
analytic network gradients with composite eight-point Gauss rules on
16, 32 and 64 panels per axis per material. All 18 numerical estimates lay
in the corresponding common intersections of the primary strict intervals.
The largest change between the last two meshes was below
$1.50\times10^{-8}$. The Gauss calculations provide numerical consistency
checks. A rigorous truncation bound for those calculations would require
additional information about the integrand between their nodes.

\noindent\textbf{Reproducing the results.}
The replication data identify each frozen weight file by SHA-256.
The twelve original problems and the external comparison share two archives.
Extract \texttt{integration-replication.zip} and \texttt{pde-supplement.zip}
from \texttt{anc/} into one directory. On Windows, use a short root such as
\verb|C:\rep\| so that nested upstream filenames fit within the legacy
260-character \texttt{MAX\_PATH} limit.
Change into the extracted \texttt{open-question-03-flux-certificate}
directory. The following command verifies the archived integral intervals,
counters and file hashes using only Python.
\begin{verbatim}
python -B external_comparison/reproduce.py --archived
\end{verbatim}
Replacing the option with \texttt{-{}-all-fixed} rebuilds the two integrators
and recomputes their endpoints at the archived terminal mesh sizes.
Fixed-mesh replay reproduced all 240 pairs of exact endpoints from the
first round (30 inputs, two methods, four targets). Omitting the option
remeasures the serial sweeps with wall-clock limits. The native build
requires a C++ toolchain, GMP and MPFR. The project also provides
\texttt{reproduce\_completion.py} for the original PDE study, including
retraining, verification of witness fields and matching of successful
network bounds.
For the four-problem pools, \texttt{REPRODUCE.md} in the manuscript
source package gives the separate commands for absolute assessment,
pairwise ranking and the two scale-study runs.

\section*{Declaration of competing interest}
The author declares no competing interests.

\section*{Funding}
This research received no specific grant from any funding agency in the public, commercial, or not-for-profit sectors.

\section*{Data and software availability}
Code, frozen network weights, study protocols, certified bounds and timing
records are archived in the project's
\href{https://github.com/tianmuliangfeng/neural-energy-error-bounds}{GitHub repository}
and in the accompanying source package (\texttt{anc/}). The twelve original
problems and external integration comparison correspond to
\href{https://arxiv.org/abs/2612.11170v1}{arXiv:2612.11170v1}
(\href{https://github.com/tianmuliangfeng/neural-energy-error-bounds/tree/946b80fc5e587c23565ed2670848ddcc6c4abfd1}{commit~\texttt{946b80f}}),
and the public comparison kernel is pinned to its upstream revision~\cite{upstream}.
The four-problem studies and additional checks in
Sections~\ref{sec:assessment}--\ref{sec:scaling} correspond to
\href{https://github.com/tianmuliangfeng/neural-energy-error-bounds/tree/b2740042eb8f0edef00bc6c270857333c7d4e57d}{commit~\texttt{b274004}},
with offline copies in \texttt{anc/abc-replication.zip} and its companion
audit folders. Replay commands are collected in \texttt{REPRODUCE.md};
fixed-mesh replays check exact numerical endpoints, whereas time-limited
runs may stop on different meshes across machines.

\section*{Declaration of generative AI and AI-assisted technologies in the manuscript preparation process}
The author used OpenAI Codex to assist with mathematical derivations, software development, and drafting and revising the manuscript. Google Gemini was used to check selected derivations, identify passages needing clarification, and assist with final revision checks. Anthropic Claude suggested revisions to the exposition and experiments. The author independently verified all proofs, code checks, and reported tables line by line, and takes full responsibility for the final manuscript.

\bibliographystyle{elsarticle-num}
\begingroup
\def\bibfont{\normalsize\raggedright}
\setlength{\bibsep}{3.8pt plus 0.8pt minus 0.4pt}
\bibliography{references}
\endgroup
\end{document}